\documentclass[options]{amsart}
\usepackage{thm-restate}
 
\makeatletter
\@ifundefined{newcounteralias}{}{%
  \renewcommand\thmt@autorefsetup{%
    \@xa\def\csname\thmt@envname autorefname
      \@xa\endcsname\@xa{\thmt@thmname}%
  }%
}
\makeatother

\usepackage{latexsym,ifthen,amssymb}
\usepackage[toc,page,title,titletoc,header]{appendix}
\usepackage{enumerate}
\usepackage{graphicx}
\usepackage{bm}
\usepackage{subfigure}
\usepackage{float}

\usepackage{tikz-cd}
\usepackage{caption}

\usepackage{multirow}
\usepackage{mathrsfs}

\usepackage{amsthm}
\usepackage{hyperref}
\usepackage{cleveref}
\usepackage{bm}
\newtheorem{theorem}{Theorem}[section]
\newtheorem{lemma}[theorem]{Lemma}
\newtheorem{claim}[theorem]{Claim}
\newtheorem{question}[theorem]{Question}
\newtheorem{proposition}[theorem]{Proposition}
\newtheorem{corollary}[theorem]{Corollary}
\newtheorem{subclaim}[theorem]{Subclaim}

\theoremstyle{definition}
\newtheorem{definition}[theorem]{Definition}

\numberwithin{equation}{section}
\theoremstyle{remark}
\newtheorem{remark}[theorem]{Remark}

\Crefname{question}{Question}{Question}
 \crefname{claim}{claim}{claims}
\Crefname{claim}{Claim}{Claims}

\def\msf{\mathsf}

\def\mcal{\mathcal}
\def\h{\hat}
\def\t{\tilde}

\def\uhr{\upharpoonright}

 \def\Domi{\mathrm{Domi}}
\def\Turingdominates{Turing dominates}
 \def\add{\odot}
 \def\ws{\mathrm{WS}}
 \def\cover{cover}
 \def\his{\mathrm{hist}}
\def\M{M}
\def\bad{bad}
\def\Rep{Rep}

\DeclareMathOperator{\dom}{dom}

 \title{Lebesgue Measure Version of Martin Conjecture }

 \author{Lu Liu}
\address{School of Mathematics and Statistics,
Central South University,
City Changsha, Hunan Province,
China. 410083}
\thanks{The author is supported by the National Natural Science Foundation of China (Grant No. 12471002).}
\email{g.jiayi.liu@gmail.com}

\begin{document}
\maketitle

\begin{abstract}
Martin's Conjecture Part I says that for every naturally defined function $f$,
for ``most" of $x\in 2^\omega$,
either $f(x) $ computes $x$ or $f(x)$ ranges in a constant Turing degree.
i.e., There is no intermediate case of loss of information of $x$
such as $f(x)<_T x$ with non constant Turing degree or $f(x)$ is Turing incomparable with $ x$.
Motivated by a  recent work of Tomasz Steifer~,  
Bjørn Kjos-Hanssen  established a Lebesgue measure version of Martin conjecture,
which says  that under the hypothesis of   Martin conjecture,
 the conclusion of Martin conjecture is 
true for (Lebesgue) almost every $x\in 2^\omega$.
We  give applications of this result, including
a unified approach for Martin's conjecture
for Martin-Measure preserving functions, order preserving functions and
regressive functions.
It is also shown that the Turing equivalence relation is not Borel bounded.

\end{abstract}

\section{Introduction}
A recurring phenomenon in mathematics is that naturally occurring
objects tend to occupy only a few distinguished levels
in an otherwise complicated hierarchy of complexity.
For instance,  
a remarkable variety of natural decision problems in $\mathrm{NP}$
turn out to be $\mathrm{NP}$-complete.
 Naturally defined enumerable Turing degrees
 are either computable degree or
$\mathbf 0'$. 
Observing this phenomenon,  Gerald Sacks
asked if there is a natural c.e. Turing degree
strictly between $\mathbf 0$ and $\mathbf 0'$. 
Motivated in part by Gerald Sacks' question,
Donald Martin proposed a classification of naturally defined
functions on the Turing degrees
(see Andrew Marks, Theodore Slaman and John Steel~\cite{MarksSlamanSteel2016}).
Martin's Conjecture Part I says that for every naturally defined function $f$,
for ``most" of $x$,
either $f(x) $ computes $x$ or $f(x)$ ranges in a constant Turing degree.
More precisely, the natural function here refers to 
 Turing invariant function:
 a function $f: 2^\omega\rightarrow 2^\omega$
is \emph{Turing invariant} iff 
$x\equiv_T y$ implies $f(x)\equiv_Tf(y)$
for all $x,y\in 2^\omega$.
The term ``most"  refers to the set of $x$ contains a Turing cone where
 a \emph{Turing cone} is a set of the form $\{x\in 2^\omega: x\geq_T a\}$
  for some   real
$a \in 2^\omega$.
\begin{question}
[Martin's Conjecture Part I]
Under $\msf{ZF}+\msf{AD}+\msf{DC}$.
Let   function $f: 2^\omega\rightarrow 2^\omega $ be
Turing invariant. Then,
\begin{itemize}
\item Either for some Turing degree $\mathbf d$,
$f(x)\in \mathbf d$ for all $x$ in some Turing cone;
\item Or $f(x)\geq_Tx$ for all $x$ in some Turing cone.
\end{itemize}
\end{question}

An important early progress towards Martin's conjecture
was made by John Steel~\cite{Steel1982} and
Theodore Slaman and John Steel~\cite{SlamanSteel1988},
who established Part II and Part I, respectively,
for uniformly Turing invariant functions.
Roughly speaking, a Turing invariant function $f$ is
\emph{uniformly Turing invariant} if indices witnessing
$f(x)\equiv_T f(y)$ is computable from indices
witnessing $x\equiv_T y$.
More recently, Patrick Lutz and Benjamin Siskind~\cite{LutzSiskind2025}
proved Part I for order-preserving functions and,
more generally, established Part I for Martin-measure
preserving functions.
Despite these advances, Part I of Martin's conjecture
remains open even for Borel functions.
 
 \noindent\textbf{Measure Martin Theorem.}
Martin's Conjecture can be seen as asking if the conclusion
holds on a large set, where large means containing a Turing cone.
There are other natural largeness notion, such 
as in terms of Lebesgue measure.
The following Measure Martin Theorem
says that (roughly speaking) Martin conjecture is true  
Lebesgue almost everywhere.

Building on recent work of Tomasz Steifer~\cite{Steifer2026},
Bj{\o}rn Kjos-Hanssen~\cite{KjosHanssen2026}
first established the following (Lebesgue) measure
version of Part I of Martin's conjecture 
\footnote{
Author was not aware of Bj{\o}rn Kjos-Hanssen's work
when writing the first version this paper.
Bj{\o}rn Kjos-Hanssen's proof has been formalized in Lean.
As a tradition in math, we write down a proof of \Cref{mmc-th00}
given by Chatgpt Astra-6.3 in
Section~\ref{mmc-secmeasureversion}. 
This proof seem to be an ``alternative" proof
or essentially same proof in a different concept.}.

\begin{restatable}[Measure Martin Theorem, Bj{\o}rn Kjos-Hanssen~\cite{KjosHanssen2026}]{theorem}{measuremcii}
\label{mmc-th00}
Let Borel function $f: 2^\omega\rightarrow 2^\omega $ be
Turing invariant.
Then we have:
\begin{itemize}
\item Either for some Turing degree $\mathbf d$,
 $f(x)\in  \mathbf d$ for almost every $x\in 2^\omega$;

\item Or $  f(x)\geq_T x$ for almost every $x\in 2^\omega$.
\end{itemize}
\end{restatable}
\begin{remark}
One of the motivation also comes from a recent remarkable result
of Tomasz Steifer~\cite{Steifer2026},
which says that Turing equivalence is not a universal
countable Borel equivalence relation.
A key ingredient in his proof is that for every
 Borel Turing invariant function $f: 2^\omega\rightarrow 2^\omega$
 with countable fibers
and every $a\in 2^\omega$,
\[
a\leq_T f(a\oplus x)
\quad\text{for almost every }x\in 2^\omega.
\]
Clearly, \Cref{mmc-th00} can be seen as a generalization 
of Tomasz Steifer's result.
\end{remark}

Unfortunately, having large Lebesgue measure 
does not imply containing a Turing cone,
say Gerald Sacks proved that the Lebesgue measure of a nontrivial Turing cone is always zero
\cite[\S10, Theorem~1]{Sacks1963}. Therefore  Measure Martin Theorem
does not directly imply Martin conjecture part I.
 On the other hand,   combining with
some game argument,   
stabilizing the two clauses on some cone,
\Cref{mmc-th00}
can be used to derive
facts holding on  a  full cone.
Below, \Cref{mmc-th002} gives another version of Measure Martin Theorem
proved in this fashion.
 Recall
the renown Martin's Cone theorem,
which followed by such game argument
(see e.g. Donald Martin~\cite{Martin1968,Martin1975}).
\begin{theorem}
[Martin's Cone Theorem \cite{Martin1968,Martin1975}]
\label{mmc-thmartincone}
For every Borel  Turing invariant set $X\subseteq 2^\omega$,
either $X$   or $2^\omega\setminus X$
contains a Turing cone.

\end{theorem}

\noindent For functions $f,g: 2^\omega\rightarrow 2^\omega$,
we say $f$ \emph{\Turingdominates } $g$  on a set $X\subseteq 2^\omega$
 iff $f(x)\geq_T g(x)$
 for all $x\in X$.

\begin{theorem}[Bj{\o}rn Kjos-Hanssen~\cite{KjosHanssen2026}]
\label{mmc-th002}
Let Borel function $f: 2^\omega\rightarrow 2^\omega $ be
Turing invariant.
\begin{itemize}
\item Either for every $a $ in some Turing cone,
$$f(a\oplus x) \equiv_T f(a)
\text{ for almost every $x\in 2^\omega$;}$$

\item Or 
$f(x)\geq_Tx$ for all $x$ in some Turing cone.
\end{itemize}

\end{theorem}
\begin{proof}[Proof of \Cref{mmc-th002} assuming \Cref{mmc-th00}]

We first derive the random-slice dichotomy of Kjos-Hanssen from
\Cref{mmc-th00}. Conversely, taking $a=0^\omega$ in the dichotomy
gives \Cref{mmc-th00}, since $0^\omega\oplus x\equiv_T x$.
For function $g: 2^\omega\rightarrow 2^\omega$
and $a\in 2^\omega$, let
function $g_a: 2^\omega\ni x\mapsto g(a\oplus x)$.
\begin{restatable}
[Bj{\o}rn Kjos-Hanssen~\cite{KjosHanssen2026}]{lemma}{measuremciii}
\label{mmc-th001}
Let Borel function $f: 2^\omega\rightarrow 2^\omega $ be
Turing invariant; let $a\in 2^\omega$.
Then we have:
\begin{itemize}
\item Either $f_a$ is almost everywhere constant Turing degree;

\item Or $a\oplus x\leq_T f(a\oplus x)$ for almost every $x\in 2^\omega$.
\end{itemize}
\end{restatable}
\begin{proof}[Proof of \Cref{mmc-th001} assuming \Cref{mmc-th00}]
This is not obtained by directly apply Measure Martin \Cref{mmc-th00}
to function $f_a: 2^\omega\ni x\mapsto f(a\oplus x)$.
To see this, suppose the ``either" case fails (otherwise we are done),
measure Martin \Cref{mmc-th00}
 only gives:
 \begin{align}\nonumber
 \text{ $x\leq_T f(a\oplus x)$ for almost every $x\in 2^\omega$.
}
\end{align}
But note that $a\oplus x\equiv_T a\oplus (x+a)$
and $x\mapsto x+a$ is measure preserving.
So, for almost every $x\in 2^\omega$,
\begin{align}\nonumber
x+a\leq_T f(a\oplus (x+a))\equiv_T f(a\oplus x).
\end{align}
Clearly $(x,x+a)\geq_T a$.
Thus we are done.

\end{proof}

Suppose $f$ does not \Turingdominates\ identity function on any Turing cone.
By Martin's Cone  \Cref{mmc-thmartincone}, the set of $z$ so that $f(z)\ngeq_T z$ contains 
a Turing cone $\mcal C$. That is,
there is some $a\in 2^\omega$ such that 
\begin{align}\label{mmc-eq2}
f(a\oplus x)\ngeq_T a\oplus x\text{ for all }x\in 2^\omega.
\end{align}
Actually, every $a\in\mcal C$ satisfies (\ref{mmc-eq2}).
Fix an $a$ in $\mcal C$.
By \Cref{mmc-th001}, for some Turing degree $\mathbf d$,
$f(a\oplus x)\in \mathbf d$ for almost every $x$.  
By Fubini's theorem,
  for almost every $x\in 2^\omega$, we have 
 for almost every $y\in 2^\omega$,
$f_a(x\oplus y)\in \mathbf d$.
Therefore, there is some $x\in 2^\omega$
such that 
for almost every $y\in 2^\omega$,
$f_a(x\oplus y) \equiv_T f_a(x)\in \mathbf d$. 
In summary, for every $a\in\mcal C$,
we find a $b\geq_T a$ (which is $a\oplus x$)
such that 
\begin{align}\label{mmc-eq3}
f(b\oplus y)\equiv_T f(b)\text{ for almost every }y\in 2^\omega.
\end{align}
But the set of $b$ satisfying (\ref{mmc-eq3}) is  Turing invariant
(and Borel).
Therefore by Martin's Cone \Cref{mmc-thmartincone},
this set
contains a Turing cone. Thus we are done.

\end{proof}

\begin{remark}
The trick in the proof of \Cref{mmc-th001}
can be seen as a toy example of the coding scheme used in
the proof of \Cref{mmc-th00}.
The idea of coding information into the difference
between two random reals has appeared in various contexts
in computability theory
(see, e.g., 
Laurent Bienvenu, Valentino Delle Rose and Wolfgang Merkle
~\cite[Theorems~5.11--5.12]{BienvenuDelleRoseMerkle2023},
Alexander Shen, Vladimir Uspensky and Nikolay Vereshchagin~\cite[\S2.3]{ShenUspenskyVereshchagin2017}).
The idea of using multiple members of  
$f([x]_T)$ to compute $x$ has been widely used in numerous of
papers studying Martin's conjecture or related topics (e.g. \cite[proof of Theorem~2.1]{SlamanSteel1988}).
See also Alistair Lachlan's earlier work on uniform enumeration operations~\cite{Lachlan1975}.
The two idea combined together,
is used in the recent work of 
  Steifer~\cite[\S3.2]{Steifer2026}.
  OpenAI~\cite[Proposition~4.1]{OpenAI2026}
also employed a similar combination of the two ideas.
 
\end{remark}

\noindent\textbf{Special cases of Martin conjecture.}
The first application of Measure Martin Theorem
is a generalization of
Martin conjecture for Martin-Measure
\footnote{The Martin-measure of a Turing invariant set $X\subseteq 2^\omega$
is either one iff $X$ contains a Turing cone or zero iff its complement contains
a Turing cone.
Therefore, a function $f: 2^\omega\rightarrow 2^\omega$
is Martin-measure preserving iff for every Turing cone $\mcal C$,
$f^{-1}(\mcal C)$ contains a Turing cone $\mcal{ \h C}$. i.e.,
$f(\mcal{ \h C})\subseteq \mcal C$. Equivalently speaking,
for every $a\in 2^\omega$, $f$
\Turingdominates\ $a$ on some Turing cone.} 
preserving functions (by Patrick Lutz and Benjamin Siskind~\cite[Theorem~3.7]{LutzSiskind2025}),
 order-preserving function (by Lutz and Siskind~\cite[\S4.3]{LutzSiskind2025}) and
 regressive functions
 (by Theodore Slaman and John Steel~\cite{SlamanSteel1988}),
 which says Martin conjecture is true for Martin-Measure preserving functions, order-preserving functions
 and regressive functions respectively.
 Let 
 \begin{align}\nonumber
 &\text{$\Domi_f$ denote the set of   $a\in 2^\omega$
  so that}\\ \nonumber
 & \text{$f$ \Turingdominates\ $a$
on some Turing cone. }
\end{align}
That is $f(x)\geq_T a$ for all
$x$ in that cone.
Martin's conjecture for Martin-Measure preserving functions 
can be equivalently stated as:
\begin{theorem}[{\cite[Theorem~3.7]{LutzSiskind2025}}. $\msf{ZF}+\msf{AD}+\msf{DC}_{\mathbb R}$]
\label{mmc-thmeasurepreservemartin}
Let Borel\footnote{The \cite[Theorem~3.7]{LutzSiskind2025} does not 
require the function $f$ to be Borel. But even for Borel functions, 
some fragment of  Axiom of Determinacy is
involved. 
} Turing invariant function $f: 2^\omega\rightarrow 2^\omega$.
Suppose $f$ does not \Turingdominates\ identity function
on any Turing cone.
Then $\Domi_f \ne 2^\omega.$ 
\end{theorem}
The generalization of \Cref{mmc-thmeasurepreservemartin}
shows that under the same hypothesis, 
 $\Domi_f$ must be countable.
Let $\mcal D(\leqslant_T a)$ denote the set of   $b\in 2^\omega$
so that $b\leq_T a$.

\begin{restatable}{theorem}{measurepreservegeneralization}
\label{mmc-th1}
Let Borel function $f: 2^\omega\rightarrow 2^\omega$
be Turing invariant.
Suppose $f$ does not \Turingdominates\ identity function
on any Turing cone.
Then 
$\Domi_f $ is countable.
Moreover, there is a Turing cone such that 
for every $b$ in this cone,
$$\mcal D(\leqslant_T b)\cap \mcal D(\leqslant_T f(b)) = \Domi_f.$$

\end{restatable}
Also note that the proof of \Cref{mmc-th1} is carried out in $\msf{ZF}$
plus Countable Choice (so is \Cref{mmc-th00}).
Clearly \Cref{mmc-th1} implies
 that if the conclusion of Martin conjecture fails for $f$,
 then $b,f(b)$ must be incomparable in a very strong sense (for all
 $b$ in some Turing cone).
 Therefore,
 two direct corollaries of \Cref{mmc-th1} are Martin's conjecture
for: regressive function (\Cref{mmc-coro0}),
where a function $f$ on $2^\omega$ is \emph{regressive}
iff $f(x)<_T x$ on a  Turing cone;
and order preserving functions (\Cref{mmc-coro1}),
where a function $f$ on $2^\omega$ is \emph{order-preserving}
iff $x\leq_Ty$ implies $f(x)\leq_T f(y)$ for all $x,y$ on a  Turing cone.

\begin{corollary}[\cite{SlamanSteel1988}]
\label{mmc-coro0}
Let Borel function $f: 2^\omega\rightarrow 2^\omega$
be Turing invariant. Suppose 
 $f(x)<_T x$ on some Turing cone $\mcal C^*$. Then, for some Turing degree $\mathbf d$,
$f(x)\in \mathbf d$ for all $x$ in some Turing cone.

\end{corollary}
\begin{proof}[Proof of \Cref{mmc-coro0} assuming \Cref{mmc-th1}]
Clearly $f$ cannot \Turingdominates\ identity function
on any Turing cone. 
By \Cref{mmc-th1},
there is a Turing cone $\mcal C$ (we may assume $\mcal C\subseteq \mcal C^*$)
 such that for every $b\in\mcal C$,
$$\mcal D(\leqslant_T b)\cap \mcal D(\leqslant_T f(b))=
\mcal D(\leqslant_T f(b)) = \Domi_f.$$
This means for some Turing degree $\mathbf d$,
$f(b)\in \mathbf d $
for all $b\in \mcal C$.

\end{proof}

\begin{corollary}[{\cite[\S4.3]{LutzSiskind2025}}]
\label{mmc-coro1}
Let Borel function $f: 2^\omega\rightarrow 2^\omega$
be Turing invariant. Suppose 
 for every $x,y $ in some Turing cone $\mcal C^*$,
 $x\leq_T y$ implies $f(x)\leq_T f(y)$. Then 
 \begin{itemize}
 \item Either for some Turing degree $\mathbf d$,
$f(x)\in \mathbf d$ for all $x$ in some Turing cone;
\item Or $f(x)\geq_Tx$ for all $x$ in some Turing cone.
\end{itemize}
\end{corollary}
\begin{proof}[Proof of \Cref{mmc-coro1} assuming \Cref{mmc-th1}]
Suppose otherwise.
By \Cref{mmc-th1}, there is Turing cone  $\mcal C$ such that 
fix any $b\in\mcal C$,
$$\mcal D(\leqslant_T b)\cap \mcal D(\leqslant_T f(b))= \Domi_f.$$
By order preserving, for any $a\geq_T b$,
$f(a)\geq_T f(b)$,
which means $f(b)\in \Domi_f$.
But $\Domi_f$ is countable,  
so there is a Turing cone $\mcal{\h C}$
such that for every $b\in\mcal{\h C}$,
$$b\geq_T \text{ every member of }\Domi_f, \text{ so }b\geq_Tf(b).$$
So $f$, 
by Martin's Cone theorem,  $f$
is either regressive on a Turing cone or $f(b)\equiv_T b$
on a Turing cone.
Thus the conclusion follows by \Cref{mmc-coro0}.
 
\end{proof}

\def\almostbound{eventually bound}

\noindent
\textbf{Non Borel bounded  of Turing equivalence.}
For $w_0,w_1\in\omega^\omega$,
we say $w_1$ \emph{\almostbound} $w_0$
(and write $w_1\geq^* w_0$) iff $w_1(n)\geq w_0(n)$
for all but finitely many $n\in\omega$.
For functions $f,g: 2^\omega\rightarrow \omega^\omega$,
we say $f$ \emph{\almostbound} $g$
iff $f(x)$ \almostbound\ $g(x)$ for all $x\in 2^\omega$.
For a Borel equivalence relation $E$ on $2^\omega$,
say $E$ is \emph{Borel bounded}
iff every Borel function $g: 2^\omega\rightarrow \omega^\omega$
is \almostbound ed by some Borel function $f: 2^\omega\rightarrow \omega^\omega$
that is a homomorphism from $E$ to $=^*$. 
i.e., $xEy$ implies $f(x)=^* f(y)$ where $w_0=^* w_1$ iff $w_0(n) = w_1(n)$
for all but finitely many $n\in\omega$.
For example, $=^*$ is Borel bounded.
To see this, for every Borel function $g: 2^\omega\rightarrow \omega^\omega$,
to have a desired Borel function $f$ \almostbound\ $g$,
for each $x\in 2^\omega$,
 let $f(x) $ be the envelop upper bound of 
 functions 
 $$
 (g(\t x): \t x\in 2^\omega, \t x\text{ agrees with }x\text{ on }[n,\infty))_{n\in\omega}.
 $$
 i.e.,
 $$f(x)(n):= \max\{g(\t x)(n): \t x\text{ agrees with }x\text{ on }[n,\infty)\}.$$
The point is, for $x=^* y$, 
eventually, the set of $z$ agree with $x$ or $y$
on $[n,\infty)$ are identical.
So $x=^*y$ implies $f(x)=^* f(y)$.
It is known that hyperfinite equivalence relation is 
Borel bounded (as argued above).
Therefore the Borel boundedness may reflect  how difficult it is to 
list elements of a equivalence class in ``good order". 
It is shown that Turing equivalence relation $\equiv_T $ is not Borel bounded.
Actually, a much stronger result holds.
\begin{restatable}{theorem}{strongnonborelbounded}
\label{mmc-prop2}
Let Borel function $f: 2^\omega\rightarrow \omega^\omega$
be a homomorphism from $\equiv_T $ to $=^*$.
Then there is a $z^*\in\omega^\omega$
and  a Turing cone $\mcal C $ 
such that for 
 every $x\in\mcal C$, every $z\in\omega^\omega$ with $z\leq_T f(x)$,
  $z\leq^* z^*$.
\end{restatable}

\begin{restatable}{corollary}{nonborelbounded}
\label{mmc-th3}
We have $\equiv_T$ is not Borel bounded.
\end{restatable}
\begin{proof}

Let Borel function $g^*: 2^\omega\rightarrow \omega^\omega$
so that for every $x\in 2^\omega$,
$g^*(x)$ \almostbound\ every $x$-computable $z\in\omega^\omega$.
We show that $g^*$ witnesses the non Borel bounded of $\equiv_T$.
That is, let Borel function $f: 2^\omega\rightarrow \omega^\omega$
be a homomorphism from $\equiv_T $ to $=^*$
(i.e., $x\equiv_T y$ implies $f(x)=^* f(y)$),
Let $z^*,\mcal C$ be promised by \Cref{mmc-prop2}
and suppose $\mcal C\subseteq \mcal D(\geqslant_T z^*)$.
 Let $x\in\mcal C$,
we have, since  
  $g^*(x)$ \almostbound\ all $x$-computable function,
 $$f(x)\leq^* z^*<^* g^*(x).$$
\end{proof}

This partly addresses a question of Alexander Kechris~\cite[Problem~8.25]{Kechris2024}.
The rest of this paper will prove \Cref{mmc-th0}
(Section \ref{mmc-secmeasureversion}), \Cref{mmc-th1} (Section \ref{mmc-specialcase}) and \Cref{mmc-prop2}
(Section \ref{mmc-secborelbound})

\subsection{Notation}

\ \\

\noindent\textbf{Computability.}
For a function $f: \subseteq 2^\omega\rightarrow 2^\omega$,
we say $f$ is \emph{computable}
iff there is a Turing functional $\Psi$ 
such that $\Psi(x) = f(x)$ for all $x\in \dom(f)$.
A set $X\subseteq \omega^\omega$
is \emph{cofinal} iff for every $x\in 2^\omega$,
there exists $y\in X$ such that $y\geq_T x$.
For  a formula $\psi$,
we say $\psi$ holds \emph{on a Turing cone}
(or simply say on a cone) iff  for some $a\in 2^\omega$, $\psi(x)$ holds 
for all $x\geq_T a$.

\noindent\textbf{Measure.}
For a measure $\lambda$ (on $2^\omega$)
and $x\in 2^\omega$,
we say $x$ is an \emph{atom}
for $\lambda$ iff $\lambda(x)>0$.
For a measurable function $f: 2^\omega\rightarrow 2^\omega$,
let $\lambda\circ f^{-1}$ denote such a measure
that $(\lambda\circ f^{-1})(A):= \lambda(f^{-1}(A))$.
We say $f$ is $\lambda$-\emph{measure preserving}
iff $\lambda\circ f^{-1} = \lambda$.

For  a formula $\psi$,
we say there are $\lambda$-\emph{positively many }
$x\in 2^\omega$ such that $\psi(x)$ holds
iff the following set has positive $\lambda$-measure:
$$
\{x\in 2^\omega: \psi(x)\}.
$$
We say $\psi(x)$ holds $\lambda$-\emph{a.e.}
(or $\psi(x)$ holds for $\lambda$-\emph{almost every} $x$) iff the following set has 
$\lambda$-measure zero:
$$
\{x\in 2^\omega: \neg\psi(x)\}.
$$
We omit $\lambda$
and simply say ``measure preserving", ``positively many", ``almost every" 
etc when $\lambda$ is the Lebesgue measure.

We let $\mu_{\mcal X}$ denote Lebesgue measure
on space $\mcal X$ (we omit $\mcal X$ when the underlying space is clear).

\section{Measure  version of Martin Conjecture}
\label{mmc-secmeasureversion}

In this section we prove the Measure Martin Theorem (\Cref{mmc-th00}).
Both Kjos-Hanssen's proof~\cite{KjosHanssen2026} and ours use
Steifer's decoding method~\cite[\S3]{Steifer2026}.
Here we first construct a computable change of coordinates that yields
injectivity on large sections (\Cref{mmc-lemstepone}).
By the zero-one law, it suffices to prove the following.
\begin{restatable}{theorem}{measuremci}\label{mmc-th0}
Let Borel function $f: 2^\omega\rightarrow 2^\omega $ be
Turing invariant.
Then we have:
\begin{itemize}
\item Either the measure $\mu\circ f^{-1}$ admits an atom;

\item Or $x\leq_T f(x)$ for positively many $x\in 2^\omega$.
\end{itemize}

\end{restatable}

We firstly describe the overall framework (Section \ref{mmc-secframe}), 
which includes two steps.

\subsection{Framework.}
\label{mmc-secframe}
We assume $\mu\circ f^{-1}$
does  not admit an atom otherwise we are done.
We conveniently identify $2^\omega\times 2^\omega$ as $2^\omega$,
say $2^\omega\times 2^\omega\ni (w,a)\leftrightarrow w\oplus a\in 2^\omega$.
\begin{enumerate}
\item Step One: It is shown that 
on a set with arbitrary large measure,
  there is a computable bijection $\phi:2^\omega\times 2^\omega \rightarrow 2^\omega$
    such that 
  from the first component of the input (of $f$) and $f(\cdot)$,
   we can 
  compute the other component. More precisely,
  for every $\delta^*>0$,
  there is a computable bijection $\phi: 2^\omega\times 2^\omega\rightarrow 2^\omega$,
  a Turing functional $\Psi$  and
  a set $X\subseteq 2^\omega\times 2^\omega$
  with $\mu(X)>1-\delta^*$ 
  such that
  \begin{align}\nonumber
  \Psi\big(w,f(\phi(w,a))\big) = a
  \text{ for all $(w,a)\in X$.
  }
  \end{align}
  In particular, this means, let $X_{w,\cdot}$ denote the set $\{a\in 2^\omega: (w,a)\in X\}$,
  we have
  \begin{align}\label{mmc-eqsteponeconclusion}
  &a\leq_T w\oplus f(\phi(w,a))\text{ for all }(w,a)\in X;\text{ and }\\ \nonumber
 &\text{The function } X_{w,\cdot }\ni a\mapsto f(\phi(w,a))\text{ is injective
 for all $w\in 2^\omega$.} 
  \end{align}

\item Step Two:
Note that the function $ f\circ \phi$ is also Borel and Turing invariant. 
For any $w\in 2^\omega$ so that 
$\mu(X_{w,\cdot})$ is large enough (say $>1-1/128$), 
taking advantage of the injective of function $X_{w,\cdot}\ni a\mapsto f\circ\phi(w,a),$
 it is shown that 
\begin{align}\label{mmc-eqsteptwoconclusion}
  w\leq_T f\circ \phi(w, a) 
\text{  for positively many $a\in X_{w,\cdot}$}.
\end{align}
\end{enumerate}
Obviously, the two conclusions on each steps (\ref{mmc-eqsteponeconclusion})
(\ref{mmc-eqsteptwoconclusion}) now gives,
there are positively many $(w,a)\in 2^\omega\times 2^\omega$
such that 
$$
(w,a)\leq_T w\oplus f(\phi(w,a))\leq_T f(\phi(w,a))\equiv_T f(w,a).
$$
 Thus we are done.

\subsection{Step One.}
Recall that our target in Step One
is the following lemma.
\begin{lemma}[Step One target]
\label{mmc-lemstepone}
Let Borel function $f: 2^\omega \rightarrow 2^\omega$  be Turing invariant
so that $\mu\circ f^{-1}$ has no atom.
For every $\delta^*>0$,
 there is a computable measure preserving bijection $\phi:2^\omega\times 2^\omega\rightarrow 2^\omega$,
  a Turing functional $\Psi$
and a Borel set $X\subseteq 2^\omega\times 2^\omega$ with $\mu(X)>1-\delta^*$
such that  
$$\Psi(w, f(\phi(w,a))) = a \text{  for all $(w,a)\in X$.}$$
\end{lemma}

\noindent\textbf{Intuition.}
To explain our coding scheme, we use this coding scheme to
prove a toy proposition
whose Turing cone version readily follows from
Martin conjecture for uniformly Turing invariant functions (Slaman and Steel~\cite{SlamanSteel1988}, John Steel~\cite{Steel1982}).

 \def\Z{\mathbb Z}

Let  finite set $S\subseteq\omega$.
It's convenient to think of element of 
$2^{\Z\times S}$ as a 0-1 matrix
where the row index and column index range
in $\Z $ and $S$ respectively.
For $\t r\in \omega$ and $\t s\in S$,
  let $\pi_{\t r,\t s}$ denotes projection
on coordinates $\t r\omega\times \{\t s\}$\footnote{Here $\t r\omega$ denote the set $\{\t rn: n\in\omega\}$.}
and  $\pi_0$ denotes projection on the rest of the coordinates.
We identify the space $\pi_0(2^{\Z\times S})\times \pi_{\t r,\t s}(2^{\Z\times S})$
with $2^{\Z\times S}$
but use both notations when necessary.

\begin{proposition}[Toy example for coding scheme]
\label{mmc-prop0}
Let function $g: 2^{\Z\times S}\rightarrow 2^\omega $ be
\begin{enumerate}
\item   uniformly Turing invariant; and
\item  roughly speaking, for some $m\in\omega$, flipping the $0^{th}$ row of $x$ changes $g(x)\uhr m$.
More precisely, for all $x,y\in 2^{\Z\times S}$ with $x,y\uhr \{0,\cdots, \t r-1\}\times S$ being identical, we have
  $$g(x)\uhr m\ne g(y+\mathbf 1_{\{0\}\times S})\uhr m.$$ 
\end{enumerate} 

 We have, there is a computable measure preserving bijection
 $$\phi: \pi_0(2^{\Z\times S})\times 
 \pi_{\t r,\t s}(2^{\Z\times S})\rightarrow 2^{\Z\times S}$$
and a Turing functional $\Psi$
such that 
for every $(w,a)\in \pi_0(2^{\Z\times S})\times 
 \pi_{\t r, \t s}(2^{\Z\times S})$, we have
$\Psi(w, g(\phi(w,a))) = a$.

\end{proposition}
\begin{proof}
In the even more extreme case that $g(x)\uhr m$ determines the
$0^{th}$ row of $x$
(i.e., $x(0,\cdot)\ne y(0,\cdot)$ implies $g(x)\uhr m\ne g(y)\uhr m$),
we can consider a shift operation  
$\theta: 2^{\Z\times S}\ni x\rightarrow \theta(x)\in  2^{\Z\times S} $
  such that $$\theta(x)(r,s) = x(r+1,s).$$
Note that 
by uniformly Turing invariant of $g$,
 for some Turing functional $\Phi $ (defined on $\subseteq 2^\omega$), we have
$$g\circ \theta = \Phi\circ g.$$
That is, 
\begin{align}\label{mmc-eq1}
&\text{We can compute $g(\theta^r(x))$ from $g(x)$ (uniformly in $r$):}\\ \nonumber
&\text{$g(\theta^r(x)) = (\Phi^r\circ g)(x)$.}
\end{align}
Thus, given $g(x)$, we can compute the $0^{th}$ row of each $\theta^r(x)$,
which is the $r^{th}$ row of $x$; thus $g(x)\geq_T x$ (via a single algorithm)
 in this extreme case.

For the general case, we flip the $r^{th}$ row (when $r\in \t r\omega$) of $w$ depending on bits of $a$.
By item (2), this enable to hide information of $a$ in $g(\cdot)$.
More specifically, for every $(w,a)\in \pi_0(2^{\Z\times S})\times 
 \pi_{\t r,\t s}(2^{\Z\times S})$,
 let $a\add w \in  \pi_0(2^{\Z\times S})$ be such that
 \footnote{We write $a(r)$ for $a(r,\t s)$ when there is no ambiguity.}
 \begin{align}\label{mmc-eqaddition}
 &\text{for every row $r\in \t r\omega$, $(a\add w)(r,\cdot) =: w(r,\cdot)+ a(r )$; and}\\ \nonumber
& \text{for every row $r\notin \t r\omega$, $(a\add w)(r,\cdot) =: w(r,\cdot)$.}
  \end{align}
That is, we flip the $r^{th}$ row of $w$ (to get the $r^{th}$ row of 
$a\add w$) iff $r\in \t r\omega$ and $a(r  ) = 1$.
Let $\phi$ denotes this flipping operation $$
\phi: \pi_0(2^{\Z\times S})\times 
 \pi_{\t r,\t s}(2^{\Z\times S})\ni (w,a)\mapsto (a\add w, a)\in 2^{\Z\times S}
$$
Clearly $\phi  $ is computable bijection and measure preserving
\footnote{It is convenient to think of $\phi$ as a linear transform alike $(u,v)\mapsto (u+v,v)$.}.

Now,
given $w$ and $g(\phi(w,a)) = g((a\add w, a))$ as input,
let's firstly see how to compute
$a(0,\t s)$.
Let $\underline w\in 2^{\Z\times S}$ 
be obtained by  copying $w$ at  coordinate
in $\dom(w)$ and
filling $0$
at each coordinate outside $\dom(w)$.
Note that 
$$
\text{row $0$ of }\phi(w,a) = \underline w(0,\cdot)+a(0).
$$
So
we simply check 
which of $\underline w(0,\cdot)+i$ (where $i\in \{0,1\}$)
is consistent with $$g(\phi(w,a))\uhr m.$$
Hypothesis item (2) entails that exactly one of $i\in\{0,1\}$
makes $\underline w(0,\cdot)+i$ consistent with $g(\phi(w,a))\uhr m$
 as to which one can be decided by looking at $$w\uhr \{0,\cdots,\t r-1\}\times S.$$
For such $i$ we have $a(0,\t s) = i$.

Now we show how to compute $a(\t rn,\t s)$
from $w$ and $g(\phi(w,a))$ 
(for each $n\in\omega$).
We firstly compute 
$g\circ\theta^{\t rn}\circ\phi(w,a)$
(from   $g(\phi(w,a))$)
 by (\ref{mmc-eq1}).
Recall the shift operation
and note that 
$$
\text{row $0$ of }\theta^{\t rn}\circ \phi(w,a) = \theta^{\t rn}( \underline w)(0,\cdot)+a(\t rn).
$$
Again, hypothesis item (2) entails that exactly one of $i\in\{0,1\}$
makes $\theta^{\t rn}( \underline w)(0,\cdot)+i$ consistent with $g\circ\theta^{\t rn}\circ\phi(w,a)\uhr m$
 as to which one can be decided by looking at $$\theta^{\t rn}( \underline w) \uhr \{0,\cdots,\t r-1\}\times S.$$
For such $i$ we have $a(\t rn,\t s) = i$.
Thus we are done.

\end{proof}

\noindent \textbf{How to overcome item (2).}
We would like that when flipping the $0^{th}$ row of $x\in 2^{\Z\times S}$
getting $\h x$, we have $f(x)\ne f(\h x)$.
This may not be possible. But with an appropriately re-arrange 
of coordinate, it will be.

\begin{restatable}{lemma}{nonatom}\label{mmc-leminject}
Let Borel function $g: 2^\omega\times 2^\omega\rightarrow 2^\omega$ be Turing invariant
\footnote{Here Turing invariant of $g$ means $(x_0,y_0)\equiv_T (x_1,y_1)$
implies $g(x_0,y_0)\equiv_T g(x_1,y_1)$.}
so that $\mu\circ g^{-1}$ has no atom.
Then for every $\delta>0$,
there is a finite subset $M\subseteq\omega$,
an $m\in\omega$ and a set $X\subseteq 2^\omega\times 2^\omega$
with $\mu(X)>1-\delta$
such that
$$g(x,y)\uhr m \ne g(x+\mathbf 1_M,y)\uhr m
\text{  \ for all $(x,y)\in X$}.$$

\end{restatable}

We delay the proof of \Cref{mmc-leminject} to Section \ref{mmc-sectechnical}.
For our purpose, we will consider the following 
space $$2^{\omega\times \Z\times S}$$
where $S$ will be a group generated freely by a finite set.
For each  $t\in \omega$ and $x\in 2^{\omega\times \Z\times S}$,
refer to $x(t,\cdot,\cdot)$ as the $t^{th}$ matrix of $x$.

\begin{lemma}[Flip]
\label{mmc-leminject2}
Let Borel function $g: 2^{\omega\times \Z\times S}\rightarrow 2^\omega$ be Turing invariant
so that $\mu\circ g^{-1}$ has no atom.
For every $N\in\omega$ and every $\delta>0$, 
there exists a finite set $M\subseteq   \omega$
with $M>N$, 
an $m\in\omega$ and
a set $X\subseteq 2^{\omega\times \Z\times S}$ with $\mu(X)>1-\delta$
such that  
$$g(x)\uhr m\ne g(x+\mathbf 1_{M\times \{0\}\times S})\uhr m
\text{ \ for all $x\in X$.}$$

\end{lemma}
\begin{proof}
We apply \Cref{mmc-leminject} via a linear map similarly as (\ref{mmc-eqaddition}).
Fix $\t s\in S$ and 
let $\pi_{N,\t s}$ denotes 
projection on coordinates $$(\omega\setminus N)\times \{0\} \times \{\t s\}$$
and $\pi_0$ denotes projection on the rest of coordinates.
Similarly as (\ref{mmc-eqaddition}),
$$
\phi: \pi_0(2^{\omega\times \Z\times S})\times \pi_{N,\t s}(2^{\omega\times \Z\times S})\ni
(w,a)\mapsto ( a\add w, a)\in 2^{\omega\times \Z\times S}
$$
where (for each $t\in \omega\setminus N$)
 we flip the $0^{th}$ row of $w(t,\cdot,\cdot)$ (getting $( a\add w)(t,0,\cdot)$) iff $a(t)  = 1$. i.e., For every $t\in \omega\setminus N$,
\begin{align}\nonumber
&( a\add w)(t,0,\cdot) = w(t,0,\cdot)+ a(t)\text{ if }r=0;\\ \nonumber
&(a\add w)(t,r,\cdot) = w(t,r,\cdot)\text{ if }r\ne 0.
\end{align}
Again, $\phi$ is a measure preserving computable bijection.
Consider the function $g\circ \phi$
on $2^{\omega\times \Z\times S}$,
which is Turing invariant so that $\mu\circ(g\circ \phi)^{-1}$
has no atom (since $\mu\circ g^{-1}$ has no atom and $\phi$ is measure preserving).
By \Cref{mmc-leminject},
there is a finite set $M\subseteq \omega\setminus N$,
 an $m\in\omega$ and $X\subseteq 2^{\omega\times \Z\times S}$
 with $\mu(X)>1-\delta$
 such that for every $(w,a)\in X$,
 $$
 g\circ \phi(w,a)\uhr m\ne g\circ\phi(w,a+\mathbf 1_M)\uhr m.
 $$
Consider the set $\phi(X)\subseteq 2^{\omega\times \Z\times S}$, 
and note that 
$$
\phi(w,a+\mathbf 1_M)  
 = \phi(w,a)+\mathbf 1_{M\times\{0\}\times S}.
$$
Therefore,
for every $x\in \phi(X)$,
$$ g(x)\uhr m\ne g(x+\mathbf 1_{M\times\{0\}\times S})\uhr m
$$
as desired.
\end{proof}

\noindent
\textbf{How to overcome the non uniformity}
For the function $f$, we do not have uniformly Turing invariant.
To overcome this,
we firstly note that 
by approximation of Borel sets,
a sufficiently long prefix of $x\in 2^\omega$ can determine,
up to arbitrary precision, the index $e$
so that $f(\theta(x)) = \Phi_e(f(x))$.
More specifically,
abusing notation, for $x\in 2^{\omega\times\Z\times S}$
let $x\uhr N$ denotes $x\uhr  N\times [-N,N]\times S_N$
(where $S_N$ is the ``first", in whatever order, $N$ elements of $S$).
\begin{claim}
[Approximation]
\label{mmc-claim0}
Let Borel  function $g: 2^{\omega\times\Z\times S}\rightarrow 2^\omega$ be Turing invariant,
for any computable bijection $\theta: 2^{\omega\times\Z\times S}\rightarrow 2^{\omega\times\Z\times S}$,
any $\delta>0$, there is an $N\in\omega$ and a set $X\subseteq 2^{\omega\times\Z\times S}$   with $\mu(X)>1-\delta$
  such that
the first index $e\in\omega$ such that $\Phi_e(g(x)) = g(\theta(x))$
is determined by $x\uhr N$
for all $x\in X$. i.e.,
For some assignment $e: 2^{N\times [-N,N]\times S_N}\rightarrow\omega$,
$\Phi_{e(x\uhr N)}(g(x)) = g(\theta(x))$.

\end{claim}
\begin{proof}
This follows by the well known facts that we can approximate 
a given Borel set in $2^\omega$ via a clopen set up to an arbitrary precision in terms
of Lebesgue measure.  
\end{proof}

\Cref{mmc-claim0} is not enough.
Because even if the original input $x:= (w,a)$ lies in $X$,
to compute $a(\t r n)$, we need to repeatedly apply 
$\theta$. i.e., $\theta(x)$ may not lie in $X$
so we can not compute $g(\theta^2(x))$.
Actually, since $\theta$ is measure preserving,
there is a good
 chance that it does not admit (non trivial) positive $\theta$-invariant set.
The key ingredient to overcome this
comes in a recent achievement of  Tomasz Steifer~\cite{Steifer2026},
where multiple ``shift" operations $(\theta_s:s<64)$ are 
considered so that for some positive set $X$,
\begin{itemize}
\item The algorithm 
$\Phi(s,\cdot)$
correctly computes $g\circ \theta_s(x)$ (from $g(x)$)
when $x\in X$ for all $s<64$; moreover, 
\item For a majority of $s<64$,
we still have $\theta_s(x)\in X$.
\end{itemize}
More precisely,
let $S$ be an infinite   group
and $S_0\subseteq S$ a finite set (to be specified)
and for each $s\in S_0$,
define operation
$
\theta_s $  on $ 2^{\omega\times \mathbb Z \times S}$
such that 
\begin{align}\label{mmc-deftheta}
\theta_s(x)(\cdot, r, \h s) = x(\cdot, r+1, s\h s)
\text{ for all $r\in\Z$ and $\h s\in S$}.
\end{align}

\begin{restatable}[{Majority, cf.~\cite[Lemma~3.2]{Steifer2026}}]{lemma}{majority}
\label{mmc-lemkey}
There is a group $S$ generated freely by a finite set $S_0$
such that 
for every Borel set $B\subseteq 2^{\omega\times \Z\times S}$ with $\mu(B)<1/32$,
 there is a set $X\subseteq B^c$
with $\mu(X)\geq 1-2\mu(B)$,
such that for every $x\in X$, there are more than   $|S_0|/2$ many $s\in S_0$
such that $\theta_s(x)\in X$.

\end{restatable}

Now we can prove \Cref{mmc-lemstepone}.

\def\flip{flip}

\noindent\textbf{Proof of Step One target \Cref{mmc-lemstepone}.}

We firstly prepare a ``good" subset $X$ of  $2^{\omega\times \Z\times S}$
in the sense that when $\phi(w,a)\in X$,
\begin{itemize}

\item we can correctly computes $a(0)$ (from $w$ and $f(\phi(w,a))$) by
deciding if the first row of $w$ is flipped (by the operation $\phi(w,a)$);
\item we can keep correctly computes $f\circ\theta_s \circ\phi(w,a))$. 
\end{itemize}

\emph{Preparing ``good" set $X$.}
Let infinite group $S$ generated freely by finite set $S_0$
be as in majority \Cref{mmc-lemkey}. 
In proof of \Cref{mmc-lemstepone}, we identify $2^{\omega\times\Z\times S}$
as $2^\omega$ (via any computable bijection of coordinates)
and regard function $f$ as defined on $2^{\omega\times \Z\times S}$.
Recall from 
(\ref{mmc-deftheta})
the definition of shift operations $(\theta_s:s\in S_0)$
on $2^{\omega\times \Z\times S}$.
Let $\delta>0$ be sufficiently small (say $\delta<1/128\wedge \delta^*/4$).
Let:
\begin{itemize}
\item By approximation \Cref{mmc-claim0},
  a Turing functional $\Theta$,
  an $N\in\omega$ and 
a set $B_0\subseteq 2^{\omega\times\Z\times S}$ with $\mu(B_0)<\delta$, so that 
\begin{align}\label{mmc-eqchoiceN}
\Theta(x\uhr N, s,f(x)) = f(\theta_s(x))\text{ \  for all $x\in B_0^c$ and all $s\in S_0$.}
\end{align}
\item By \flip\ \Cref{mmc-leminject2} (and use approximation argument again),
 a finite set $M\subseteq \omega$ with $M>N$, integers $m,N_1\in\omega$,
 an assignment $$f_m: 2^{N_1\times [-N_1,N_1]\times S_{N_1}}\rightarrow 2^m$$
and set $B_1\subseteq  2^{\omega\times\Z\times S}$
with $\mu(B_1)<\delta$
such that  
\begin{align}\label{mmc-eqchoiceN1}
&f_m(x\uhr N_1)   = f(x)\uhr m,\\ \nonumber
&f_m\bigg((x+\mathbf 1_{M\times \{0\}\times S})\uhr N_1\bigg) 
 = f(x+\mathbf 1_{M\times \{0\}\times S})\uhr m\text{ \ and }\\ \nonumber
 &f(x)\uhr m \ne f(x+\mathbf 1_{M\times \{0\}\times S})\uhr m
\text{ \ for all $x\in B_1^c$.}
\end{align}
\end{itemize}

Now by \Cref{mmc-lemkey} let $X\subseteq B_0^c\cap B_1^c$ so that $\mu(X)>1-4\delta$
and for every $x\in X$,
\begin{align}\label{mmc-eqchoiceX}
\text{more than }|S_0|/2\text{ many }s\in S_0
\text{ makes }\theta_s(x)\in X.
\end{align}

\ \\

\emph{Coding: defining $\phi$.}
Let arbitrary $\t r\in \omega $ so that $\t r>N_1\vee N$;
let arbitrary representation $\t t\in M$ of $M$;
let $\pi_{ \t r }$ denote the projection on coordinates
$\{\t t\}\times \t r\omega\times \{id_S\}$
 and $\pi_0$ be the projection on the rest of coordinates.
Define $$\phi: \pi_0(2^{\omega\times\Z\times S})\times 
\pi_{  \t r }(2^{\omega\times\Z\times S}) 
\ni (w,a)\mapsto
(w\add a,a) \in 2^{\omega\times \Z\times S}$$ 
where \footnote{For $a\in \pi_{\t r}(2^{\omega\times\Z\times S})$,
we write $a(\t rn)$ for $a(\t t, \t rn, id_S)$
and $a(r) $ is not defined for $r\notin \t r\omega$.
} for each matrix $t\in M$, we flip the $\t rn^{th}$ row
of the $t^{th}$ matrix
of $w$ depending on $a(\t rn)$,
\begin{align}
(w\add a)(t,\t rn, \cdot) = w(t,\t r n,\cdot)+ a(\t rn)\text{ if }t\in M\\ \nonumber
(w\add a)(t,r,\cdot) = w(t,r,\cdot)\text{ if  }t\notin M\text{ or }r\notin \t r\omega.
\end{align}

Now we show how to compute $a$ from $w, f(\phi(w,a))$
when $\phi(w,a)\in X$.

\ \\

\emph{Decoding via $w, f(\phi(w,a))$ (when $\phi(w,a)\in X$): Computing $a(\t r\cdot 0)$.}
The decoding is done by looking at $f(\phi(w,a))\uhr m$
to decide if $\phi(w,a)$ flips the $0^{th}$ row of 
$w(t,\cdot,\cdot)$ (for  $t\in M$)
where  flips implies $a(0) = 1$ and non flip implies $a(0) = 0$.

More precisely, 
let $\underline w\in 2^{\omega\times \Z\times S}$ 
be obtained by  copying $w$ at  coordinate
in $\dom(w)$ and
filling $0$
at each coordinate outside $\dom(w)$.
Note that 
\footnote{The bit $a(0)$ at right hand side
locates at coordinate $(\t t,0,id_S)$.},
$$\phi(w,a)\uhr N_1 =  (\underline w\uhr N_1)+a(0)\cdot\mathbf 1_{M\times \{0\}\times S} .$$
Denote the right hand side as $w_{N_1,i^*}$ (where $i^*=a(0)$).
By choice of $N_1$ and $X$ (see (\ref{mmc-eqchoiceN1})),
\begin{align}\nonumber
&f_m(w_{N_1,i^*}) = f(\phi(w,a))\uhr m\text{ and }\\ \nonumber
&f_m(w_{N_1,0})\ne f_m(w_{N_1,1}) 
\end{align}
Thus, there is a unique $i\in \{0,1\}$ such that $f_m(w_{N_1,i}) = f(\phi(w,a))\uhr m$
and this $i$ must be $a(0)$.

\emph{Decoding from $w, f(\phi(w,a))$ (when $\phi(w,a)\in X$): Computing $a(\t r\cdot 1)$.}
In this case, we will need to compute $f\circ \theta_{s_0}\cdots\theta_{s_{\t r-1}}\circ\phi(w,a)$.
We only have 
\begin{align}\nonumber
\Theta\bigg(\phi(w,a)\uhr N, s, f\circ\phi(w,a)\bigg) =f\circ \theta_s\circ\phi(w,a).
\end{align}
That is, the computation needs $\phi(w,a)\uhr N$.
Although we don't have $\phi(w,a)$ in hand,
but the key note here is that for all $(\h w,\h a)\in 2^{\omega\times\Z\times S}$
\begin{align}\nonumber
&\phi(\h w,\h a)\uhr N  = \h w\uhr N;\text{ more generally}\\ \nonumber
&\theta_{s_0}\cdots\theta_{s_{n-1}}\circ\phi(\h w,\h a)\uhr N
 = \theta_{s_0} \cdots \theta_{s_{n-1}}(\h w)\uhr N.
\end{align}
This is why we only code bits outside domain $N\times [-N,N]\times S_N$.
So there are 
Turing functionals $(\Phi_s: s\in S_0)$ so that  for all $(\h w,\h a)\in 2^{\omega\times\Z\times S}$
\begin{align}\nonumber
\Phi_s(\h w,f\circ\phi(\h w,\h a)) = \bigg(\theta_s(\h w), \Theta\bigg(\phi(\h w,\h a)\uhr N, s, f\circ\phi(\h w,\h a)\bigg)\bigg)
\end{align}
Therefore, we can define iteration of $(\Phi_s:s\in S_0)$.
Let $S_0^n$ denote the set of group element $s\in S $
so that $s= s_0\cdots s_{n-1}$ for some $s_0,\cdots,s_{n-1}\in S_0$
(since $S_0$ generates $S$ freely, such decomposition of $s$ is unique so
we may identify  $S_0^n $ as a product of $n$ copies of $S_0$).
We write $\theta_{s_0}\circ\cdots\circ\theta_{s_{n-1}}$ as $\theta_s$
where $s= s_0\cdots s_{n-1}$. Similarly for $$\Phi_s:= \Phi_{s_0}\circ\cdots\circ \Phi_{s_{n-1}}.$$
We say $s\in S_0^n$ is \emph{good }  iff
\begin{align}\nonumber
&\text{the second component of }\Phi_s(w,f\circ\phi(w,a))
 = f\circ \theta_s\circ\phi(w,a)\text{ and }\\ \nonumber
& \theta_s\circ\phi(w,a)\in X.
\end{align}
 Note that by choice of $X$ (\ref{mmc-eqchoiceX}), 
$s$ being good
implies
\begin{align}\nonumber
\text{ There are more than $|S_0|/2$ many $\h s\in S_0$ such that
 $\h ss$ is still good.}
\end{align}
Therefore, there is a tree   $T\subseteq S_0^{\leqslant \t r}$ 
(where an immediate successor of $s\in S_0^n$ takes the form $\h s s$ for some $\h s\in S_0$)
with its leaves  contained in $S_0^{\t r}$
(denote by $\ell(T)$ the set of leaves of $T$)
such that 
\begin{itemize}
 \item Every node $s$ of $T$ is good;
\item Tree $T$ is \emph{bushy} in the sense every non leaf node
of $T$ admits more than $|S_0|/2$ many immediate successors in $T$.
\end{itemize}
 We do not know which node is in $T$. But the point is,
 decoding via a good $s\in S_0^{\t r}$ gives the correct bit $a(\t r)$.
 More precisely, for every $s\in S_0^{\t r}$, note that
 \begin{align}\nonumber
 \theta_s\circ \phi(w,a)\uhr N_1 = \theta_s(\underline w)\uhr N_1+ 
 a(\t r)\cdot \mathbf 1_{M\times \{0\}\times S}.
 \end{align}
 Denote the right hand side as $w_{s,N_1,i^*}$ (where $i^*=a(\t r)$).
 If $s$ is good, so $$\theta_s\circ\phi(w,a)\in X,$$
by choice of $N_1$ and $X$ (see (\ref{mmc-eqchoiceN1})), we have
\begin{align}\label{mmc-eqvote}
&f_m(w_{s,N_1,i^*})  = f\circ\theta_s\circ\phi(w,a)\uhr m\\ \nonumber
&\hspace{2.2cm}=\bigg(\text{the second component of }\Phi_s(w, f\circ\phi(w,a))\bigg)\uhr m\text{ and }\\ \nonumber
&f_m(w_{s,N_1,0})\ne f_m(w_{s,N_1,1}) 
\end{align}
Thus,  there is a unique $i\in \{0,1\}$ such that 
\begin{align}\label{mmc-eqvote2}
f_m(w_{s,N_1,i}) = \bigg(\text{the second component of }\Phi_s(w,f\circ\phi(w,a))\bigg)\uhr m
\end{align}
and this $i$ must be $a(\t r)$.
  We refer to (\ref{mmc-eqvote2}) as  \emph{$s$ votes for $i$} \footnote{Note that for some $s\in S_0^{\t r}$,
  the computation $\Phi_s(w, f\circ\phi(w,a))$ may not 
  converge,
  or there no $i\in \{0,1\}$
  so that (\ref{mmc-eqvote2})
  happens,
   in which case it is seen as $s$ does not vote.
  It is also possible that $s$ votes for two $i\in \{0,1\}$.
  The event $s$ vote for $i$ is $\Sigma_1^0$
  (relative to $w, f(\phi(w,a))$).};
  so (\ref{mmc-eqvote}) says that every good $s\in S_0^{\t r}$
  votes (uniquely) to the correct bit   (in particular, every leaf $s$ of $T$ votes 
  correctly).
  
  To decode $a(\t r)$, simply wait for a moment 
  so that there is a bushy tree $T^*\subseteq S_0^{\leqslant \t r}$
  with $\ell(T^*)\subseteq S_0^{\t r}$ and $i\in \{0,1\}$ so that every leaf of $T^*$
  votes for $i$.
  Note that   
 there cannot be two bushy trees $T_0,T_1$ in $S_0^{\leqslant \t r}$
 with $\ell(T_0),\ell(T_1)\subseteq S_0^{\t r}$  
such that their leaves are mutually disjoint.
Thus, 
such $i$ must be $a(\t r)$. Thus we are done decoding $a(\t r)$
from  $w, f(\phi(w,a))$.

\emph{Decoding from $w, f(\phi(w,a))$ (when $\phi(w,a)\in X$): Computing $a(\t r\cdot n)$.}
On general,
there is a bushy tree $T\subseteq S_0^{\leqslant \t rn}$
with $\ell(T)\subseteq S_0^{\t rn}$
such that
every node of $T$ is good; therefore
 every leaf of $T$ votes for $a(\t r n)$.
 But there can be only one $i^*\in \{0,1\}$
 for which there is a bushy tree $T^*\subseteq S_0^{\leqslant \t rn}$
 with $\ell(T^*)\subseteq S_0^{\t rn}$ such that every leaf of $T^*$
 votes for $i^*$.
 This gives a procedure to decode $a(\t r n)$.

We have shown that for every $(w,a)\in \phi^{-1}(X)$,
the computation of $a$ (from $w$ and $f(\phi(w,a))$) succeeds.
But $\phi$ is measure preserving so $$\mu(\phi^{-1}(X))>1-4\delta> 1-\delta^*$$
thus we are done proving \Cref{mmc-lemstepone}.

\subsection{Step Two}
Recall that our Step Two target is

\begin{lemma}[Step Two target]
\label{mmc-lemsteptwo}
Let Borel  function $f: 2^\omega\times 2^\omega\rightarrow 2^\omega$ be Turing invariant.
Let  $w\in 2^\omega$ so that 
$f_w: 2^\omega\ni a\mapsto f(w,a)\in 2^\omega$
is injective on   a Borel set $A\subseteq 2^\omega $ with $\mu(A)>1-1/128$.
Then we have, 
$w\leq_T f(w,a)$ for positively many $a\in A$.

\end{lemma}

The proof is similar and easier than that of \Cref{mmc-lemstepone}
since we now have injective of $f_w\uhr A$ which saves the  flip \Cref{mmc-leminject2}.
In \Cref{mmc-lemstepone}, we hide information of $a$ in $w$,
now we hide information of $w $ in $a$
(getting $\h a$); then, from $f_w(a)$ and $f_w(\h a)$, we can hopefully
 recover an initial segment of $a$ and $\h a$
 (when both $a,\h a$ lies in certain subset of $A$);
comparing the two initial segment enables 
to decode $w$.
Actually, a much simpler version of this argument 
is used in the proof of \Cref{mmc-th001}

Let group $S$ be freely generated by finite set $S_0$
(to be specified).
Identify $2^\omega$ with $2^{\Z\times S}$
and regard $f_w$ as a function on $2^{\Z\times S}$.
Similarly as (\ref{mmc-deftheta}),
for each $s\in S_0$,
define shift operation $\theta_s$ on $2^{\Z\times S}$:
\begin{align}\nonumber
\theta_s(a)(r,\h s):= a(r+1,s\h s)
\text{ for all $r\in\Z$ and $\h s\in S$}.
\end{align}
We need the majority lemma for the space $2^{\Z\times S}$. 
\begin{restatable}[{Majority, cf.~\cite[Lemma~3.2]{Steifer2026}}]{lemma}{majorityii}
\label{mmc-lemkeyii}
There is a group $S$ generated freely by a finite set $S_0$
such that 
for every Borel set $B\subseteq 2^{  \Z\times S}$ with $\mu(B)<1/32$,
 there is a set $X\subseteq B^c$
with $\mu(X)\geq 1-2\mu(B)$,
such that for every $x\in X$, there are more than   $0.8\cdot |S_0|$ many $s\in S_0$
such that $\theta_s(x)\in X$.

\end{restatable}
\begin{proof}
 Similarly as \Cref{mmc-lemkey} and omitted.
\end{proof}

For $a\in 2^{\Z\times S}$ and $N\in\omega$, write $a\uhr N$ for $a\uhr [-N,N]\times S_N$.

\begin{claim}\label{mmc-claim2}
For every $\delta>0$, 
there is an $m\in\omega$, an assignment 
$f_1: 2^m\rightarrow \{0,1\}$
and  a set $X\subseteq A$ with 
$\mu(X)>\mu(A)-\delta$
such that 
$$f_1\big(f_w(a)\uhr m\big) = a(0,id_S)
\text{ for all $a\in X$}.$$

\end{claim}
\begin{proof}
This simply follows from the injective of $f_w$ on $A$
and approximation of Borel set.
\end{proof}

Since $f_w$ is injective on $A$,
for most of  $a\in A$, 
from $f_w(a)$, we can firstly recover $a\uhr N$
(for a sufficiently large $N$) and then
decide the index $e$ (from $a\uhr N$) so that $\Phi_e(s,f_w(a)) = f_w(\theta_s(a))$. 
More precisely,
\begin{claim}\label{mmc-claim3}
For every $\delta>0$,
there is
a Turing functional $\Theta$ and
 a set $X\subseteq A$ with 
$\mu(X)>\mu(A)-\delta$
such that 
\begin{align}\nonumber
\text{$\Theta(s,f_w(a)) = f_w(\theta_s(a))$
for all $a\in X$ and $s\in S_0$.
}
\end{align}

\end{claim}
\begin{proof}
Similarly as \Cref{mmc-claim0} and omitted.
\end{proof}

Now we can prove \Cref{mmc-lemsteptwo}.

\noindent\textbf{Proof of \Cref{mmc-lemsteptwo}}

\emph{Preparing ``good" set $X$.}
Recall that the desired ``good" set $X$ should have:
 when $a\in X$,
we can compute, from $f_w(a)$,  $f_w(\theta_s(a))$
(for all $s\in S_0$) and recover $a(0,id_S)$.

By \Cref{mmc-claim2} \Cref{mmc-claim3}, \Cref{mmc-lemkeyii}
let Borel set $X\subseteq   A$ with $\mu(X)>1-1/64$
such that 
for some Turing functional $\Theta$,
some $m\in\omega$ and assignment $f_1: 2^m\rightarrow \{0,1\}$,
we have,  for every $a\in X$, 
\begin{align}\label{mmc-eqrecover}
&f_1\big(f_w(a)\uhr m\big) = a(0,id_S);\\ \label{mmc-eqtheta}
&\Theta(s,f_w(a)) = f_w(\theta_s(a))\text{ for all }s\in S_0;\\ \label{mmc-eqmajority}
&\text{there are more than $0.8\cdot |S_0|$ many $s\in S_0$ so that }
\theta_s(a)\in X. 
\end{align}

\emph{Coding: defining $a\add w$.}
Simply let 
\begin{align}\nonumber
&(a\add w)(r,\cdot) := a(r,\cdot)+w(r)\text{ if }r\in \omega;\\ \nonumber
&(a\add w)(r,\cdot):= a(r,\cdot)\text{ if }r\notin \omega.
\end{align}
Note that $a\mapsto a\add w$ is measure preserving
and $(w,a)\equiv_T (w,a\add w)$,
which means $f_w(a)\equiv_T f_w(a\add w)$.
 Thus, it suffices to show that $w$ is computable from $f_w(a)\oplus f_w(a\add w)$
 for positively many $a$.

\emph{Decoding from $  f_w( a)$ and $f_w(a\add w)$ (when $a,a\add w\in X$): Computing $w(0)$.}
Suppose $a,a\add w\in X$, we decode $w(0)$ from
$  f_w( a)$ and $f_w(a\add w)$.
By (\ref{mmc-eqrecover}), we simply look at 
$$
f_1(f_w(a)\uhr m) = a(0,id_S)\text{ and }f_1(f_w(a\add w)\uhr m)
 = a(0,id_S)+ w(0).
$$
Thus $$w(0) = f_1(f_w(a)\uhr m) + f_1(f_w(a\add w)\uhr m) .$$

\emph{Decoding from $  f_w( a)$ and $f_w(a\add w)$ (when $a, a\add w\in X$): Computing $w(r)$.}
Again, for $s\in S_0$, write $\Theta(s,\cdot)$ as $\Theta_s(\cdot)$;
for $s = s_0\cdots s_{n-1}\in S_0^n$,
let $$\Theta_s:= \Theta_{s_0}\circ\cdots\circ \Theta_{s_{n-1}}\text{ and }
\theta_s:= \theta_{s_0}\circ\cdots\circ\theta_{s_{n-1}}.$$
Again, an element $s\in S_0^n$ is \emph{good} iff
\begin{align}\nonumber
&\Theta_s(f_w(a)) = f_w\circ\theta_s(a)\text{ and 
}\Theta_s(f_w(a\add w)) = f_w\circ\theta_s(a\add w);\text{ moreover }\\ \nonumber
&\theta_s(a),\theta_s(a\add w)\in X.
\end{align}
Again, by (\ref{mmc-eqmajority})(\ref{mmc-eqtheta}),
for every good $s\in S_0^n$,
\begin{align}\nonumber
\text{ there are
more than $0.6\cdot|S_0|  $ \ \footnotemark
many $\h s\in S_0$
so that $\h s s$ is still good. }
\end{align}
\footnotetext{  Not
$0.8\cdot|S_0|$ many since 
each of $\t a\in \{a,a\add w\}$ eliminate (less than $0.2\cdot |S_0|$ many)
$\h s\in S_0$, in the sense $\theta_{\h s s}(\t a)\notin X$.
So $a,a\add w$ together eliminates less than $0.4\cdot |S_0|$ many 
$\h s\in S_0$.} 

Again, there is a tree   $T\subseteq S_0^{\leqslant   r}$ 
with $\ell(T)\subseteq S_0^{  r}$
such that 
\begin{itemize}
 \item Every node $s$ of $T$ is good;
\item Tree $T$ is \emph{bushy} in the sense every non leaf node
of $T$ admits more than $0.6\cdot |S_0| $ many immediate successors in $T$.
\end{itemize}
Again, every good $s\in S_0^r$ (in particular every $s\in \ell(T)$) votes for $w(r)$
since 
\begin{align}\nonumber
&f_1\bigg(\Theta_s(f_w(a))\uhr m\bigg)+f_1\bigg(\Theta_s(f_w(a\add w))\uhr m\bigg)\\ \nonumber
\text{by good of $s$\ \ \ \ \ \ }
=& f_1\bigg(f_w\circ \theta_s(a) \uhr m\bigg)+f_1\bigg(f_w\circ \theta_s(a\add w)\uhr m\bigg)\\ \nonumber
&\text{since } \theta_s(a),\theta_s(a\add w)\in X
\text{ and }
(\ref{mmc-eqrecover})\\ \nonumber
 =&\theta_s(a)(0,id_S)+\theta_s(a\add w)(0,id_S) \\ \nonumber
\text{for some }
\overline s\in S \ \ \ \ \ =&a(r,\overline s)+(a(r,\overline s)+ w(r)) = w(r).
\end{align}
Again, for the unique $i\in \{0,1\} $ so that 
there is a bushy tree $T^*\subseteq S_0^{\leqslant r}$
with $\ell(T^*)\subseteq S_0^r$ so that all its leaves vote
for $i$, we have $i= w(r)$. Thus we are done.

We have shown that for every $a\in 2^{\Z\times S}$,
if $a,a\add w\in X$, then $$w\leq_T f_w(a)\oplus f_w(a\add w)\equiv_T f_w(a).$$
On the other hand, since $\mu(X)>1-1/32$ and $a\mapsto a\add w$
is measure preserving, the set of $a\in 2^{\Z\times S} $ so that $a,a\add w\in X$
has measure $>1-1/16$. Thus we are done.

\subsection{Proof of technical lemmas}\label{mmc-sectechnical}
We now prove the technical lemmas involved in the two steps.

\nonatom*
\begin{proof}
Let $\h x,\h y,\h z\in 2^\omega$ be uniformly random
and independent of each other.
First we observe that 
\begin{claim}\label{mmc-claim1}
$\mathbb P(g(\h x,\h y) \equiv_T  g(\h z,\h y)) = 0$.
\end{claim}
\begin{proof}
 
Suppose otherwise. By zero-one law,
we actually have
\[
\mathbb P\big(
g(\h x,\h y)\equiv_T g(\h z,\h y)
\big)=1.
\]
Let $x_0,x_1,y_0,y_1\in 2^\omega$ be  
uniformly random and independent of each other.
Since $g(x,y)\equiv_T g(y,x)$
  we have,
with probability one:
\begin{align*}
g(x_0,y_0)
&\equiv_T g(x_1,y_0)\\
&\equiv_T g(y_0,x_1)\\
&\equiv_T g(y_1,x_1)\\
&\equiv_T g(x_1,y_1).
\end{align*}
 
Clearly, this means there is a Turing degree $\mathbf d$
such that $g(x,y)\in \mathbf d$ for almost every $(x,y)\in 2^\omega\times 2^\omega$.
Thus, a contradiction to non atom of $\mu\circ g^{-1}$.

\end{proof}
By \Cref{mmc-claim1}
we have, for almost every $(x,y,z)\in 2^\omega\times 2^\omega\times 2^\omega$,
$$
g(x,y)\not\equiv_T g(x+z,y).
$$
By Fubini's theorem, for some $z_0\in 2^\omega$,
for almost every $(x,y)\in 2^\omega\times 2^\omega$
$$
 g(x,y)\not\equiv_T g(x+z_0,y).
$$

By approximation of Borel set,
there is a $X \subseteq 2^\omega\times 2^\omega$
with $\mu(X )>1-\delta/3$
together with an assignment $g_{N,m}: 2^N\times 2^N\rightarrow 2^m$
(for some $N\in\omega$)
such that for every $(\h x,\h y)\in X$, it holds that $(\h x+z_0,\h y)\in X $ and
\begin{itemize}
\item $g(\h x,\h y)\uhr m\ne g(\h x+z_0,\h y)\uhr m$;
\item $g(\h x,\h y)\uhr m = g_{N,m}(\h x\uhr N, \h y\uhr N)$.
\end{itemize}
Let $\t z_0$ be such that $\t z_0\uhr N = z_0\uhr N$
and $\t z_0(n) = 0$ for all $n\geq N$.
We have, for every $(\h x,\h y)\in X$ with $(\h x+\t z_0,\h y)\in X$,
we have
\begin{align}
g(\h x,\h y)\uhr m &= g_{N,m}(\h x\uhr N,\h y\uhr N)
\ne g(\h x+z_0,\h y)\uhr m\\ \nonumber
 &=  g_{N,m}((\h x+z_0)\uhr N,\h y\uhr N)
  \\ \nonumber
  &= g_{N,m}((\h x+\t z_0)\uhr N,\h y\uhr N)
  = g(\h x+\t z_0,\h y)\uhr m
\end{align} 
  Since $(\h x,\h y)\mapsto (\h x+\t z_0,\h y)$
  is measure preserving,
  there is a $\h X\subseteq X$
  with $$\mu(\h X)>1-2/3\cdot\delta$$
 such that for every $(\h x,\h y)\in \h X$,
 it holds that $(\h x+\t z_0,\h y)\in \h X$.
 Clearly the set $\h X$
 together with $M:= \{n: \t z_0(n) = 1\} $ is as desired.

\end{proof}

\majority*

\begin{proof}
We give a sketched proof. 
Recall that 
$L^2(2^{\omega\times \Z\times S})$
denote the set of (real valued) square integrable function
on $2^{\omega\times \Z\times S}$
and let 
$L_0^2(2^{\omega\times \Z\times S})$
denote the set of function $f \in L^2(2^{\omega\times \Z\times S})$
with mean zero: 
$$
\int f(x)d\mu(x) = 0.
$$
For each $s\in S$,
 regard $\theta_s$
as an operator on $L^2(2^{\omega\times \Z\times S})$,
namely 
$f\mapsto \theta_s\cdot f:= f\circ \theta_s$.
It is shown that, let
operator $$\theta:=\frac{1}{|S_0|} \sum_{s\in S_0}\theta_s,$$ we have
\begin{claim}\label{mmc-claim4}
$$ \bigg\|\frac{1}{|S_0|}\sum_{s\in S_0}\theta_s\bigg\|_{L_0^2(2^{\omega\times\Z\times S})}\leq 1/4.$$
\end{claim}
\begin{remark}
[Why \Cref{mmc-claim4} suffices]
For $f\in L^2_0(2^{\omega\times\Z\times S})$,
  the $L^2$-norm of $\theta\cdot f$ being small is seen
 seen as the variance of $\theta\cdot f$ being small.
 Consider the function $1_B - \mu(B)$
 \footnote{This is the
 centralized characteristic function of $B$.} on $2^{\omega\times \Z\times S}$
 which belongs to $L^2_0(2^{\omega\times \Z\times S})$.
 If $\|\theta\cdot (1_B-\mu(B))\|$ is small,
 then for (Lebesgue) ``most" of $x\in 2^{\omega\times \Z\times S}$,
 we have 
 \begin{align}
 &\big(\theta\cdot(1_B-\mu(B))\big)(x) \approx 0,
 \text{ that is} \\ \nonumber
 &(\theta\cdot 1_B)(x) = \frac{1}{|S_0|}\sum_{s\in S_0}1_B(\theta_s(x))\approx \mu(B).
 \end{align}
 Actually, 
 let $B_1\subseteq 2^{\omega\times \Z\times S}$
 be the set of $x\in 2^{\omega\times \Z\times S}$
 such that 
 \begin{align}\label{mmc-eqdefbad}
 \frac{1}{|S_0|}\sum_{s\in S_0}1_B(\theta_s(x))\geq 1/2,
 \end{align}
  by Chebyshev
 inequality,
\begin{align}\label{mmc-eq122}
(1/2-\mu(B))^2\mu(B_1)\leq& \|\theta\cdot (1_B-\mu(B))\|_{L^2(2^{\omega\times \Z\times S})}^2
\\ \nonumber
\leq &\|\theta\|^2_{L_0^2(2^{\omega\times \Z\times S})}\cdot \mu(B)(1-\mu(B))\\ \label{mmc-eq123}
\text{by \Cref{mmc-claim4}}\ \ \ \ \ \mu(B)\leq 1/16 \Rightarrow&
\mu(B_1)\leq \frac{1}{2}\mu(B).
\end{align}
Write this as $B_1 = \bad(B)$
(so $\mu(\bad(\t B))\leq 2\mu(\t B)$ for all Borel set $\t B$).
Let
 \begin{align}\nonumber
 &\h B_1:= B\cup B_1; \text{ similarly let}\\ \nonumber
 &B_2:= \bad(\h B_1)\text{ and }\\ \nonumber 
&\h B_2:= \h B_1\cup B_2 =B\cup \bad(B) \cup \bad(B\cup \bad(B))  = 
B\cup \bad(\h B_1) \cdots \\ \nonumber
&\h B_{n+1}:= B\cup \bad(\h B_n)\cdots\\ \nonumber
\text{so\ \ }
&\mu(\h B_{n+1})\leq \mu(B)+\frac{1}{2}\mu(\h B_n).
\end{align}
By (\ref{mmc-eq123}) and induction
(and hypothesis $\mu(B)<1/32$), $\mu(\h B_n)\leq 2\mu(B)$ for all $n\in\omega$.
Let $\h B:= \cup_n \h B_n $ and $X:= \h B^c$ so $\mu(\h B)\leq 2\mu(B)$. 
By definition (\ref{mmc-eqdefbad}) of $\bad(\cdot)$,
we have $\bad(\h B) \subseteq \h B$.
Unfolding the definition of $\bad$, we have
$X$ is as desired.

\end{remark}
\begin{proof}

For every finite set 
$F\subseteq \omega\times\Z\times S$,
let $\chi_F: 2^{\omega\times\Z\times S}\rightarrow \mathbb R$
be the Walsh function:
\begin{align}\nonumber
\chi_F(x):= (-1)^{\sum_{\alpha\in F} x(\alpha)}.
\end{align}
It is known that  
\begin{align}\nonumber
&\text{The set of Walsh function consists of }\\ \nonumber
&\text{an orthogonal basis of 
}L^2(2^{\omega\times \Z\times S});\\ \nonumber
&\text{The set of Walsh function with nonempty $F$ consists of }\\ \nonumber
&\text{an orthogonal basis of 
}L_0^2(2^{\omega\times \Z\times S}) 
\end{align}
since  they are pairwise orthogonal, have $L^2$-norm one,
and their linear span includes all functions
depending on finitely many coordinates.

The function $(\theta_s: s\in S_0)$ can be seen as  defined
by the action of $S_0$ on coordinates. We extend this definition 
to all $s\in S$.
Fix the unique homomorphism $\varphi:S\rightarrow\Z$ such that 
$\varphi(s) = 1$ for all $s\in S_0$.
For every $s\in S$,
every coordinate $(t,r,\h s)\in \omega\times \Z\times S$,
let $s$ act on the coordinate
 $$s\cdot (t,r,\h s):= (t, r+\varphi(s), s\h s).$$
And let function 
$$\theta_s(x)(t,r,\h s):= x(s\cdot (t,r,\h s)).$$
 Note that for every finite set 
$F\subseteq \omega\times\Z\times S$,
\begin{align}\nonumber
\theta_s \cdot \chi_F = \chi_{s\cdot F}
\text{\ \ \ where $s\cdot F:= \{s\cdot u: u\in F\}$.
 }
\end{align}
Moreover, for every nonempty finite set $F\subseteq \omega\times \Z\times S$,
\begin{align}\nonumber
\text{there is no $1_S\ne s\in S$ such that $s\cdot F = F$
since $S$ is free. }
\end{align}
Therefore, for finite sets $F_0,F_1\subseteq \omega\times \Z\times S$,
the relation $F_0\sim F_1$ defined by
 $$(\exists s\in S)[  s\cdot F_0 = F_1]$$
is a equivalence relation.
Let $H_F$ be the closed subspace
of $L_0^2(2^{\omega\times \Z\times S})$ spanned by 
$\{\chi_{\t F} : \t F\sim F\}$.
Clearly,  pick one representative  from each equivalence class $[F]_\sim$ 
and denote by $\Rep$ the set of these representatives,
the space
$L^2_0(2^{\omega\times\Z\times S})$
is an orthogonal direct sum of 
$(H_F: F\in \Rep, F\ne\emptyset )$.
Therefore, it suffices to prove that 
\begin{align}\label{mmc-eq19}
\bigg\|\frac{1}{|S_0|}\sum_{s\in S_0}\theta_s\bigg\|_{H_F}\leq 1/4
\end{align}
for all $F\in \Rep$.
Also note that element of 
$H_F$ can be identified as 
that of $\ell^2(S)$. i.e., The map
\begin{align}\label{mmc-eq20}
\sum_{s\in S} \xi_s\chi_{s\cdot F}\mapsto (\xi_s: s\in S) 
\end{align}
is isometric.
For each $s\in S$, the action of $\theta_s$ on $\ell^2(S)$
is naturally defined as 
$$
(c_{\h s}: \h s\in S)\mapsto (c_{s^{-1}\h s}: \h s\in S).
$$
To prove (\ref{mmc-eq19}), it suffices to prove that
\footnote{Since $\frac{1}{|S_0|}\sum_{s\in S_0}\theta_s$
is exchangeable with the map (\ref{mmc-eq20}).}
\begin{subclaim}
We have
 \begin{align}\nonumber
\bigg\|\frac{1}{|S_0|}\sum_{s\in S_0}\theta_s\bigg\|_{\ell^2(S)}\leq \frac{2}{\sqrt{|S_0|}}.
\end{align}
\end{subclaim}
\begin{proof}
For each $s\in S$, we identify $s$
with its irreducible $(S_0\cup S_0^{-1})$-word sequence
\footnote{An example is $s_0 s_1 s_2^{-1}$ where $s_0,s_1,s_2\in S_0$
are distinct; and a non example is $s_0 s_1^{-1}s_1 s_2$.}.
For each $s\in S_0$,
consider the set
$W_s\subseteq S$ which is the set of $\h s\in S$
so that (as a word sequence) $\h s$ starts with $s^{-1}$.
Clearly $(W_s: s\in S_0)$ are mutually disjoint.
Let $\Pi_s: \ell^2(S)\rightarrow \ell^2(S)$
denotes the projection on $\ell^2(W_s)$
and $\overline \Pi_s$ denotes the projection on $\ell^2(S\setminus W_s)$.
Consider such decomposition of $ \theta_s$:
\begin{align}\nonumber
&\theta_s = \theta_s\Pi_s+ \theta_s\overline \Pi_s; \text{ and }\\ \label{mmc-eq22}
&\sum_{s\in S_0}\theta_s = \sum_{s\in S_0}\theta_s\Pi_s+ \sum_{s\in S_0}\theta_s\overline\Pi_s.
\end{align}
We analyze the two terms on the right hand side of (\ref{mmc-eq22}).

For the first term, key note is that (for every $\xi\in \ell^2(S)$)
\begin{align}\label{mmc-eq23}
&\text{$(\Pi_s\xi : s\in S_0)$ are mutually orthogonal.}
\end{align}
Therefore (since $\|\theta_s\| = 1$), for every $\xi\in \ell^2(S)$, 
\begin{align}\label{mmc-eq25}
\bigg\|\sum_{s\in S_0}\theta_s\Pi_s\xi\bigg\|^2&\leq 
\bigg(\sum_{s\in S_0}\|\theta_s\Pi_s\xi\|\bigg)^2\\ \nonumber
\text{by Chauchy-Schwarz inequality\ \ \ \ }&\leq
\bigg(\sum_{s\in S_0} 1^2\bigg)\cdot \bigg( \sum_{s\in S_0}\|\theta_s\Pi_s\xi\|^2\bigg)\\ \nonumber
\text{since }\|\theta_s\| = 1\ \ \ &=|S_0|\cdot \bigg(\sum_{s\in S_0}\|\Pi_s\xi\|^2\bigg)\\ \nonumber
&\overset{(\ref{mmc-eq23})}{\leq } |S_0|\cdot \|\xi\|^2.
\end{align}

For the second term, key note is that 
\begin{align}\label{mmc-eq24}
&\text{$(\theta_s\overline\Pi_s\xi : s\in S_0)$ are mutually orthogonal.}
\end{align}
So similarly as (\ref{mmc-eq25}),
we have for every $\xi\in \ell^2(S)$, 
\begin{align}\label{mmc-eq26}
\bigg\|\sum_{s\in S_0}\theta_s\overline\Pi_s\xi\bigg\|^2\leq |S_0|\cdot\|\xi\|^2.
\end{align}
Combine (\ref{mmc-eq25})(\ref{mmc-eq26}) together we have
\begin{align}\nonumber
\bigg\|\frac{1}{|S_0|}\sum_{s\in S_0}\theta_s\bigg\| &\leq
\frac{1}{|S_0|}\bigg(\|\sum_{s\in S_0}\theta_s\Pi_s\bigg\|+
\bigg\|\sum_{s\in S_0}\theta_s\overline\Pi_s \bigg\|
\bigg)\\ \nonumber
&\leq \frac{2}{\sqrt{|S_0|}}.
\end{align}

\end{proof}

\end{proof}

\end{proof}

\section{Special Case of Martin Conjecture}
\label{mmc-specialcase}
Our goal in this section 
is to prove 
the following generalization of Martin conjecture for Martin-Measure preserving
functions. 
\measurepreservegeneralization*

\begin{proof}
Employing a game,
we transform the conclusion of Measure Martin \Cref{mmc-th002}
 to the smallness
of $\mcal D(\leqslant_T b)\cap \mcal D(\leqslant_T f(b))$
on a cone.
Fix the function $f$ as in \Cref{mmc-th1}.
So by \Cref{mmc-th002},
there is a Turing cone $\mcal C$ such that 
for every $a\in\mcal C$,
\begin{align}\label{mmc-eqdefC}
f(a\oplus b) \equiv_T f(a)
\text{ for almost every $b\in 2^\omega$.}
\end{align}
We consider 
a game where player I, II 
each controls a real $x,y$ respectively and together
form another real $z$.
The goal of player II is to entail $z\nleq_T f(x\oplus y)$.

\begin{definition}\label{mmc-def0}
At each round $n\in\omega$,
player I firstly presents 
an $i_n\in \{0,1\}$
and two incomparable binary strings
$\sigma_{n,0},\sigma_{n,1}\succ \sigma_n$
(where $\sigma_0$ is empty string);
then player II 
choose one of the strings, by presenting  $j_n\in \{0,1\}$
(i.e. Player II chooses $\sigma_{n,j_n}$).
Let $\sigma_{n+1}:= \sigma_{n,j_n}$.

\end{definition}
Let $x,y$ be the binary reals generated by the two players:
 $$x:= i_0i_1\cdots, \ \ y:= j_0j_1\cdots\text{ and let }z:= \cup_n \sigma_n.$$

\begin{definition}[Winning criterion ]
We say player II \emph{wins}
iff $z\nleq_T f(x\oplus y)$. 

\end{definition} 
 
 Since $f$ is Borel,
 it follows by determinacy for Borel set 
 (see e.g. \cite{Martin1975}) that 
 one of the two players has winning strategy.
 
 \begin{lemma}
 [Player II wins]
 \label{mmc-lemwin}
 We have player II has a winning strategy.
 \end{lemma}
 \begin{proof}
 Suppose otherwise, so player I has a winning strategy
 (denoted as $\ws_I$).
  When player I plays by $\ws_I$
  the whole game history
  (which consists of $x,z,y$) is computable 
 in the real $y$ given by player II together with $\ws_I$.
 i.e., $$x,z\leq_T (\ws_I,y).$$
 Sometimes we write $x(\ws_I,y)$, $z(\ws_I,y)$
 to emphasize $x,z$ is determined by $y$ when 
 player I plays the strategy $\ws_I$.
 
 Regard $y$ as $y_0\oplus y_1$.
 Player II fix a $y_0$  in  a Turing cone high enough,
 say $$y_0\in \mcal C \text{ and }y_0\geq_T \ws_I$$
 where $\mcal C$ is 
 defined by (\ref{mmc-eqdefC}). And
  let $y_1\in 2^\omega$ be uniformly random.
 Since $x\oplus y\equiv_T y$ (since $y_0\geq_T \ws_I$),
 by \Cref{mmc-th002},
with probability one:
$$
 f(x\oplus (y_0\oplus y_1))\equiv_T f(y_0\oplus y_1)\equiv_T f(y_0).
$$
 On the other hand, the map
 $y_1\mapsto z(\ws_I,y_0\oplus y_1)$ is injective,
 so with probability 0:
 $$
 z(\ws_I,y_0\oplus y_1)\leq_T f(y_0).
 $$
 In particular, there is some $y_1\in 2^\omega$
 such that $$z\nleq_T f(x\oplus (y_0\oplus y_1)).$$
 Thus player II wins, a contradiction.

 \end{proof}
 
 By \Cref{mmc-lemwin}, player II has a winning strategy denoted as 
 $\ws_{II}$. 
 A crucial observation here is that 
\begin{align}\nonumber
\text{for any $\t z\nleq_T \ws_{II}$,
player I  can force player II to yield 
$\t z$.}
\end{align} 
Then, since player II wins,
$\t z\nleq_T f(x\oplus y)$. And this holds on a Turing cone
since player I has the flexibility to control $x$.
More precisely,

\begin{lemma}[Key lemma]
\label{mmc-lemkeyiii}
For every binary real $\t z\nleq_T \ws_{II}$,
when player II plays the strategy $\ws_{II}$,
there is an action sequence of player I so that 
$z = \t z$.
\end{lemma} 
\begin{proof}
Suppose otherwise.
At round $n$,
player I (presenting whatever bit $i_n$)
try to entail that the chosen binary string
$\sigma_{n,j_n}$ is a prefix of $\t z$.
If player I can keep achieving this,
then the yielded $z$ will be $\t z$.
So by the otherwise hypothesis, there is a 
round $n$ that player I cannot  achieve this.
That is,
for every two incomparable binary strings
$\sigma_{n,0},\sigma_{n,1}\succ \sigma_n$
with $\sigma_{n,j}\prec \t z$,
player II will choose the other one.
i.e., $j_n = 1-j$.
Also suppose $n$ (say $n=0$) is the first round that player I cannot 
achieve this, so $\sigma_n\prec\t z$.

Now taking advantage of this failure,
we will show that $\t z\leq_T \ws_{II}$.
This is because, at this round, for every two incomparable 
binary strings, $\ws_{II}$
always select one of them that is incomparable with $\t z$.
More specifically, suppose player I has computed $\t z\uhr N = \tau$,
to compute $\t z(N)$,
player I presents $\tau^\smallfrown 0, \tau^\smallfrown 1$ and see which 
string player II chooses, say player II chooses $\tau^\smallfrown j$.
Then player I knows that $\t z(N) = 1-j$.

\end{proof}
 
 Note that in the proof of \Cref{mmc-lemkeyiii}, player I 
 can presents any $x$.
 i.e.,
\begin{lemma}[Key lemma slightly improved]
\label{mmc-lemkey4}
For every binary real $\t z\nleq_T \ws_{II}$,
every $\t x\in 2^\omega$,
when player II plays the strategy $\ws_{II}$,
there is an action sequence of player I so that 
$x=\t x$, $z = \t z$ and $y\leq_T (\t x, \t z, \ws_{II})$.
\end{lemma} 
\begin{proof}
  Same as \Cref{mmc-lemkeyiii}.
   The reason $y\leq_T (\t x, \t z, \ws_{II}) $ is due to  
  oracle $(\t x, \t z, \ws_{II})$ can (computably) simulates the whole game.
\end{proof}
 But $\ws_{II}$ entails player II win.
 So (when player II plays strategy $\ws_{II}$) for the yielded $\t z$,
 we have $\t z\nleq_T f(x\oplus y)$.
In summary, for  every $\t z\nleq_T \ws_{II}$, every $\t x\geq_T (\ws_{II},\t z)$,
 when player II plays the strategy $\ws_{II}$,
there is an action sequence of player I so that 
 \begin{align} \nonumber
x=\t x, z = \t z, y\leq_T \t x
\text{ and }\t z\nleq_T f(x\oplus y) \equiv_T f(\t x).
 \end{align}

 That is, for every $\t z\nleq_T \ws_{II}$,
    every $\t x$ in the Turing cone
 $\mcal D(\geqslant_T (\ws_{II},\t z))$,
 $$
\t z\nleq_T f(\t x).
 $$
 Therefore,
 $\Domi_f\subseteq \mcal D(\leqslant_T \ws_{II})$ is countable.
 Applying Martin's Cone \Cref{mmc-thmartincone} countably many times
 \footnote{This is where we use Countable Choice.},
 there is a cone $\mcal C$
  such that 
 \begin{align}\label{mmc-eq4}
\text{ for every $a\in \mcal C$,
 $\mcal D(\leqslant_T f(a))\cap  \mcal D(\leqslant_T \ws_{II}) = \Domi_f$.}
 \end{align}
 
 We can also summarize the result as,
 for every $\t x\geq_T \ws_{II}$,
 every $\t z\leq_T \t x$ with $\t z\nleq_T \ws_{II}$,
 there is   an action sequence of player I so that 
 \begin{align} \nonumber
x=\t x, z = \t z, y\leq_T \t x
\text{ and }\t z\nleq_T f(x\oplus y) \equiv_T f(\t x).
 \end{align}
 That is,
 for every $\t x$ in the cone $\mcal D(\geqslant_T \ws_{II})$,
 $$\mcal D(\leqslant_T\t x)\cap \mcal D(\leqslant_T f(\t x)) 
 \subseteq\mcal D(\leqslant_T \ws_{II}). $$
 Combine with (\ref{mmc-eq4}), for every $\t x\in \mcal C\cap  \mcal D(\geqslant_T \ws_{II})$,
 we have
 \begin{align}\nonumber
 &\mcal D(\leqslant_T\t x)\cap \mcal D(\leqslant_T f(\t x))
 \\ \nonumber
 =& \mcal D(\leqslant_T \ws_{II})\cap \mcal D(\leqslant_T f(\t x)) = \Domi_f.
 \end{align} 
 Thus
 we are done.
 
 \end{proof} 

\section{Non Borel bounded of Turing equivalence}
\label{mmc-secborelbound}
The goal of this section is to prove the following 
non Borel boundedness of Turing equivalence relation.

 \strongnonborelbounded*

Naturally, $=^*$ is a much simpler equivalence relation
so this map $f$ losses a lot of information of its input.
We let $\mcal D_\omega(\leqslant_T a)$ denote the 
set of $x\in\omega^\omega$ such that $x\leq_Ta$.
\begin{lemma}\label{mmc-lem2}
On some Turing cone, for every $a$
in this cone, 
there is a countable set $F_a\subseteq \omega^\omega$
such that $\mcal D_\omega(\leqslant_T f(a\oplus x))\subseteq F_a $
for almost every $x\in 2^\omega$.

\end{lemma}
\begin{proof}

To realize that $f$ losses a lot of information of its input.
Let $\varphi: \omega^\omega\rightarrow 2^\omega$
be an injection, say $\varphi(x):= 
$ the characteristic function of the graph of $x$.
Consider such a function $$
g: 2^\omega\ni x\mapsto x(0)\cdot\sigma_0\cdot x(1)\cdot\sigma_1\cdot x(2)\cdot\sigma_2\cdots
\in 2^\omega
$$
where $(\sigma_n\in 2^{<\omega}: n\in\omega)$
is fixed (independent of $x$)
such that fix some incomputable $a_0\in 2^\omega$,
for  every $x\in 2^\omega$,
$g(x)\ngeq_T a_0$.
This is done by finite extension argument.
Consider 
function $$h:= g\circ\varphi\circ f.$$
Note that $h$ is Turing invariant
by hypothesis on $f$. Moreover,
$h$ cannot \Turingdominates\ identity function
on any Turing cone since it cannot \Turingdominates\ 
$a_0$ at any input.
Therefore, by Measure Martin   \Cref{mmc-th002},
there is a Turing cone $\mcal C$
such that for every $a\in\mcal C$,
$$
h(a\oplus x) \equiv_T h(a)\text{ for almost every }x\in 2^\omega.
$$
In particular,
for every $a\in\mcal C$,
there is a countable set (namely $[h(a)]_T$) $H_a\subseteq \omega^\omega$
such that 
$$
[h(a\oplus x)]_T\subseteq  H_a\text{ for almost every }x\in 2^\omega.
$$
Since $g,\varphi$ are injective,
this is also true for $f$.
i.e., For every $a\in\mcal C$, there is a countable set   $\t F_a\subseteq \omega^\omega$
such that
$$
[f(a\oplus x)]_T\subseteq  \t F_a\text{ for almost every }x\in 2^\omega.
$$
This justifies the conclusion.

\end{proof}

\subsection{The game.}
Using \Cref{mmc-lem2}, we firstly derive a 
simpler proposition which is intuitive but not enough though.
\begin{proposition}
\label{mmc-prop1}
There is a $z^*\in\omega^\omega$
such that for every $z\not\leq^* z^*$,
there is a Turing cone $\mcal C_z$ 
such that for every $x\in\mcal C_z$,
$z\nleq_T f(x)$. 
\end{proposition}
\noindent Note that to prove \Cref{mmc-th3},
the desired proposition would be: there is a $z^*\in\omega^\omega$
and a Turing cone $\mcal C$  
such that for every $z\nleq^* z^*$ and every $x\in\mcal C$,
$z\nleq_T f(x)$
(which in particular implies for every $x\in\mcal C$,
$f(x)\leq^* z^*$).

\begin{proof}
Let $\mcal C$ be the Turing cone promised by \Cref{mmc-lem2}.
Now similarly as \Cref{mmc-th1}, we define 
a game where each player presents   some bits at each round and
yielding $x,y\in 2^\omega$ respectively and 
together they yield a 
sequence $I_0,I_1,\cdots$ of integer intervals.
Winning of player II is defined as 
this sequence does not ``capture" any
member of $\mcal D_\omega(\leqslant_T f(x\oplus y))$.
Just like \Cref{mmc-lemwin2}, 
it will be shown that player II can win via 
a somewhat random winning strategy;
on the other hand, 
when player II plays the winning strategy,
 player II can achieve the following:
 for any large $z\in\omega^\omega$ 
  (meaning $z\nleq^* z^*$ where $z^*$
only depends on $\ws_{II}$)
player I can force player II to yield
sequence of integer interval
that ``captures" $z$.
Combine together, we will have
\begin{align}\nonumber
\text{ for any $z\nleq^* z^*$,
$z\notin \mcal D_\omega(\leqslant_T f(x\oplus y))$.}
\end{align}

\begin{definition}\label{mmc-def1}
At each round $n\in\omega$,
player I firstly presents 
an $i_n\in \{0,1\}$
and $2^n$ many mutually disjoint integer intervals
$I_{n,0},\cdots, I_{n,2^n-1}$; 
then player II 
choose one of the interval, by presenting $n$ bits:  $j_n\in 2^n$
(i.e. Player II chooses $I_{n,j_n}$).

\end{definition}
Let $x,y$ be the binary reals generated by the two players:
 $$x:= i_0i_1\cdots, \ \ y:= j_0j_1\cdots\text{ and let }I_n
 \text{ be the chosen interval at round $n$.}$$

\begin{definition}[Winning criterion ]
We say player II \emph{wins}
iff
\begin{align}\nonumber
&\text{for every $z\in \mcal D_\omega(\leqslant_T f(x\oplus y))$,}\\ \label{mmc-eq5}
&\text{for all but finitely many $n\in\omega$,
$z(n)\notin  I_n$. }
\end{align}

\end{definition}

In this proof, we refer to (\ref{mmc-eq5})
as $(I_n: n\in\omega)$
does not \emph{\cover} $z$.
Similarly as \Cref{mmc-lemwin},
\begin{lemma}
 [Player II wins]
 \label{mmc-lemwin2}
 We have player II has a winning strategy.
 \end{lemma}
\begin{proof}
Suppose otherwise. By Borel determinacy,
player I has a winning strategy, namely $\ws_I$.
Again, we show player II could defeat $\ws_I$
by
a random strategy.
Again, regard $y$ as $y_0\oplus y_1$
and fix $y_0$ in a Turing cone high enough, say 
$$
y_0\in\mcal C\text{ and }y_0\geq_T \ws_I.
$$
Player II simply choose $y_1$ uniformly randomly.
By choice of $\mcal C$
(and recall $F_a$ from \Cref{mmc-lem2}),
with probability one:
\begin{align}\label{mmc-eq7}
\mcal D_\omega(\leqslant_T f(x\oplus y)) =\mcal D_\omega(\leqslant_T f(  y))
\subseteq F_{y_0}.
\end{align}
For each $z\in F_{y_0}$, at each round $n\in \omega$,
let's look at the event $\mathrm{Ev}_{z,n}$:
\begin{align}\nonumber
  z(n)\in I_{n,j_n}.
\end{align}
Since $I_{n,0},\cdots, I_{n,2^n-1}$
are mutually disjoint,
at most one of them, say $I$,
could have $z(n)\in I$.
 Although $y_0$ is fixed,
 player II is still choosing uniformly randomly 
 among a subset of $\{I_{n,0},\cdots,I_{n,2^n-1}\}$
 with size at least $2^{n/2-1}$.
 So $$\mathbb P(\mathrm{Ev}_{z,n})\leq \frac{1}{2^{n/2-1}}.$$
 Therefore, by Borel--Cantelli lemma,
 with probability one, finitely many of events $(\mathrm{Ev}_{z,n}:n\in\omega)$
 happens, which means
 \begin{align}\label{mmc-eq6}
&\text{for all but finitely many $n\in\omega$, 
$z(n)\notin  I_n$. }
\end{align}
 Since $F_{y_0}$ is countable,
 with probability one, for every $z\in F_{y_0}$,
 (\ref{mmc-eq6}) holds.
Thus, combining with (\ref{mmc-eq7}),
a contradiction to player I winning.

\end{proof}

By \Cref{mmc-lemwin2},
player II has a winning strategy, namely $\ws_{II}$.
Next, taking advantage of winning strategy of player II,
it is shown that there is a $z^*\in \omega^\omega$
such that for every $z\nleq^* z^*$,
player I can force player II to yield
a sequence of integer intervals $(I_n: n\in\omega)$
\cover ing $z$
(while $x$ attains an arbitrary member in a Turing cone).
The key observation for this is the following.

\begin{lemma}
[Key observation]
\label{mmc-lem1playerIstrategy}
There is a function 
$\M(\his,i )$
mapping  
a game history $\his$, say
up to round $n$,
and $i\in \{0,1\}$
 to an integer $\M(\his,i)$
such that 
the following holds.
For every $n\in\omega$, every game history $\his$ up to round $n-1$
and every integer interval 
$J\geq \M(\his,i)$,
if $\his$ is the game history up to round $n-1$
and player I presents bit $i$ at round $n$,
then  
player I can then force strategy $\ws_{II}$
to yield $J$ at round $n$ (by presenting certain tuple of integer intervals).

\end{lemma}
\begin{proof}
Suppose otherwise 
this function cannot be defined 
on game history  $\his $ up to round $n-1$
and $i\in \{0,1\}$.
That is, 
 for every $M\in\omega$,
 there is an integer interval $J>M$
 so that when $\his$ is the game history up to round $n-1$
 and player I presents $i$
 at round $n$,
 there is no way for player I (at round $n$)
 to force player II to yield interval $J$;
in which case (in this proof) we say $J$ \emph{witnesses}
for $M$.
But consider such a tuple of integer intervals
$J_0<J_1<\cdots<J_{2^n-1}$
so that $J_{\t n}$ witnesses for $\max J_{\t n-1}$
(for each $\t n<2^n$).
Suppose $\his$ is the game history up to round $n-1$
and now we are in round $n$,
player I  (after presenting $i$), 
could presents   intervals $J_0,\cdots,J_{ 2^n-1}$
(since they are mutually disjoint
this is a valid action), which makes player II choosing one of them,
a contradiction to them being  witnesses.

\end{proof}

\noindent
\emph{Simulate the game.}
Let $z^*\in\omega^\omega$ to be specified
and $z\in\omega^\omega$ so that $z\nleq^* z^*$.
Player I would like to (when player II plays strategy $\ws_{II}$):
\begin{align}\label{mmc-eq8}
&\text{for infinitely many $n\in\omega$ with $z(n)>z^*(n)$, }\\ \nonumber
&\text{make player II   choose an interval $I_n$
so that $z(n)\in I_n$;}
\end{align}
moreover, player I yield $\t x\in 2^\omega$
where $\t x$  could
compute the game history ($\t x$ depends on $z,z^*$ and will be specified later).
If this holds, then by player II winning, we have $$z\notin \mcal D_\omega(\leqslant_T f(\t x\oplus \t y)) = \mcal D_\omega(\leqslant_T f(\t x)).$$
Moreover, it will be shown that every $\t x$ in a cone can (computably) simulate
such a game history.
A \emph{$(\t x,\ws_{II})$-consistent} game history is a game history 
yielded when player II plays strategy $\ws_{II}$ and player I presents bit $\t x(n)$
at round $n$. 

Let's see how player I could achieve (\ref{mmc-eq8}) (when player II plays strategy $\ws_{II}$).
Suppose the game has been played up to round 
$n_0-1$ with game history $\his_0$.
Player I would like  to find an $n_1\in\omega$
with $$z(n_1)>z^*(n_1),$$
 a $(\t x,\ws_{II})$-consistent game history $\his_1$ extending $\his_0$
 up to round $n_1-1$
and a $i\in \{0,1\}$
so that:
upon $\his_1$ is yielded by round $n_1-1$ and
player I presenting $\t x(n_1)$ at round $n_1$,
player I can further make player II to choose an interval
$I$ such that 
\begin{align}\label{mmc-eq9}
z( n_1 )\in I.
\end{align}

So, for the desired  $z^*$, it suffices
to  satisfy:
\begin{itemize}
\item
For every $n_0\in\omega$,
\emph{every} $\h x\in 2^\omega$,
every $(\h x,\ws_{II})$-consistent game history $\his_0$
up to round $n_0-1$, 
for all but finitely many $n_1>n_0$,
there exists a $(\h x,\ws_{II})$-consistent game history $\his_1$ up to round $n_1-1$
and
extending $\his_0$ such that  
$M(\his_1, \h x(n_1))<z^*(n_1)$.
\end{itemize}
The reason we want $$M(\his_1, \t x(n_1))<z^*(n_1)$$
is that since $z(n_1)>z^*(n_1)$, we have
 $$z(n_1)>M\big(\his_1, \t x(n_1)\big),$$
by choice of $M(\his_1,\t x(n_1))$,
this to entail the existence of an interval $I$
as (\ref{mmc-eq9}) (see \Cref{mmc-lem1playerIstrategy}).

Note that such $z^*\in\omega^\omega$ exists
\footnote{Actually $z^*$ can
be chosen to be $\ws_{II}''$-computable.} 
since the set of 
$(\cdot, \ws_{II})$-consistent
game history up to round $n$
is countable (where $(\cdot,\ws_{II})$-consistent
means $(\t x,\ws_{II})$-consistent for some $\t x$).
Clearly, for any $z\nleq^* z^*$,
we have every  
\begin{align}\label{mmc-eq11}
\t x\geq_T (\ws_{II}, z^*,z)
\end{align}
can computably simulate the game.
i.e., There is a $\t x$-computable 
 game history,
 where player II plays strategy $\ws_{II}$, and $x=\t x$ and $ \t x\geq_T\t x\oplus y$
such that $(I_n:n\in\omega)$   \cover s $z$,
which means (since player II wins) $z\nleq_T f(x\oplus y)\equiv_T f(\t x)$.
This justifies the conclusion of \Cref{mmc-prop1}.
\end{proof}
As commented below  \Cref{mmc-prop1},
we would like the Turing cone to be independent of $z$
which is not case (see (\ref{mmc-eq11})).

\subsection{Proof of Theorem \ref{mmc-prop2}.}

Equivalently,
we show that 
there is a $z^*\in\omega^\omega$
and  a Turing cone $\mcal C $ 
such that for every 
$z\nleq^* z^*$, every $x\in\mcal C$, we have 
$z\nleq_T f(x)$.  
We consider the same game \Cref{mmc-def1} 
with a slightly different winning criterion.
\begin{definition}[Winning criterion ]
We say player II \emph{wins} (the game \Cref{mmc-def1})
iff
\begin{align}\nonumber
&\text{for every $z\in \mcal D_\omega(\leqslant_T f(x\oplus y))$,}\\ \label{mmc-eq51}
&\text{for all but finitely many $m\in\omega$,
$z(m)\notin\cup_{n: n\geq m}  I_n$. }
\end{align}

\end{definition} 
In this proof, we refer to (\ref{mmc-eq51})
as $(I_n: n\in\omega)$
does not \emph{\cover} $z$.
Again,
\begin{lemma}
[Player II wins]
 \label{mmc-lemwin3}
 We have player II has a winning strategy.
\end{lemma}
\begin{proof}
Same as \Cref{mmc-lemwin2}.
\end{proof}
Again, denote by $\ws_{II}$ the winning strategy of player II.
\begin{lemma}
[Key observation]
\label{mmc-lem1playerIstrategy2}
There is a function 
$\M(\his,i )$
mapping  
a game history $\his$, say
up to round $n$,
and $i\in \{0,1\}$
 to an integer $\M(\his,i)$
such that 
the following holds.
For every $n\in\omega$, every game history $\his$ up to round $n-1$
and every integer interval 
$J\geq \M(\his,i)$,
if $\his$ is the game history up to round $n-1$
and player I presents bit $i$ at round $n$,
then  
player I can then force strategy $\ws_{II}$
to yield $J$ at round $n$ (by presenting certain tuple of integer intervals).

\end{lemma}
\begin{proof}
Same as \Cref{mmc-lem1playerIstrategy}.
\end{proof}

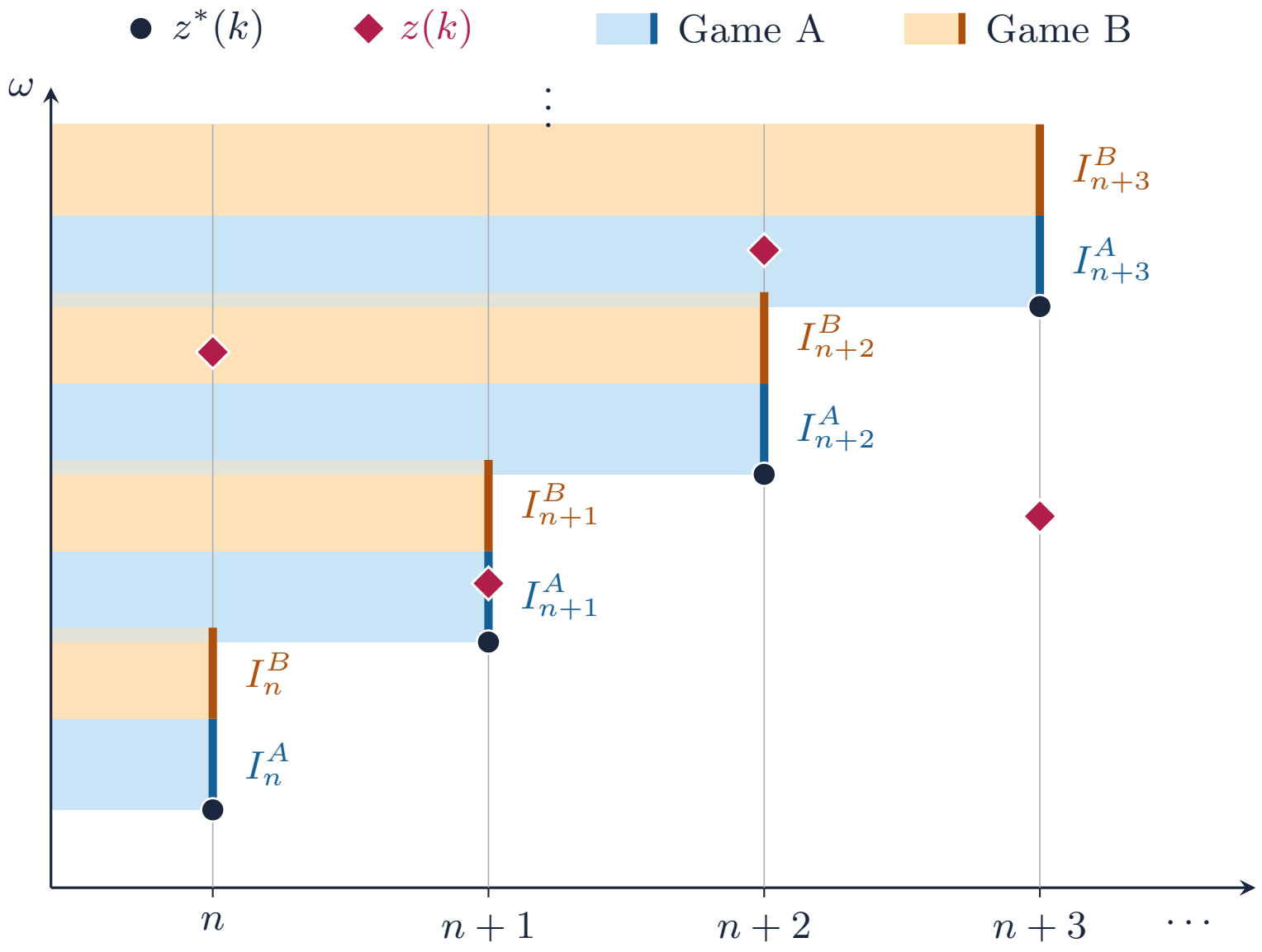
\begin{figure}[htbp]
\centering
\begin{tikzpicture}[x=.96cm,y=.96cm,font=\small]
\definecolor{cvInk}{HTML}{19263B}
\definecolor{cvBlue}{HTML}{155F97}
\definecolor{cvAmber}{HTML}{AC510D}
\definecolor{cvRed}{HTML}{B21E4A}
\definecolor{cvSky}{HTML}{C9E4F7}
\definecolor{cvSand}{HTML}{FFE1B8}
\color{cvInk}
\def\cvbase#1#2{\filldraw[fill=cvInk,draw=white,line width=.5pt] (#1,#2) circle[radius=2.65pt];}
\def\cvpoint#1#2{\filldraw[fill=cvRed,draw=white,line width=.55pt] (#1,#2) ++(0,3.8pt) -- ++(3.8pt,-3.8pt) -- ++(-3.8pt,-3.8pt) -- ++(-3.8pt,3.8pt) -- cycle;}
\foreach \xx/\yy in {1.35/.65,3.65/2.05,5.95/3.45,8.25/4.85}{
  \fill[cvSky] (0,\yy) rectangle (\xx,{\yy+.76});
  \fill[cvSand] (0,{\yy+.76}) rectangle (\xx,{\yy+1.52});
}
\foreach \xx/\yy in {1.35/2.05,3.65/3.45,5.95/4.85}{
  \fill[cvSky!50!cvSand] (0,\yy) rectangle (\xx,{\yy+.12});
}
\draw[->,>=stealth,semithick] (0,0) -- (10.05,0);
\draw[->,>=stealth,semithick] (0,0) -- (0,6.68) node[left] {$\omega$};
\foreach \xx/\yy/\zz/\idx in {1.35/.65/4.47/n,3.65/2.05/2.54/n+1,5.95/3.45/5.32/n+2,8.25/4.85/3.10/n+3}{
  \draw[cvInk!38,line width=.3pt] (\xx,0) -- (\xx,6.37);
  \draw (\xx,0) -- ++(0,-.08) node[below] {$\idx$};
  \draw[cvBlue,line width=1.9pt] (\xx,\yy) -- ++(0,.76)
    node[midway,right=3pt] {$I^A_{\idx}$};
  \draw[cvAmber,line width=1.9pt] (\xx,{\yy+.76}) -- ++(0,.76)
    node[midway,right=3pt] {$I^B_{\idx}$};
  \cvbase{\xx}{\yy}
  \cvpoint{\xx}{\zz}
}
\node at (9.52,-.30) {$\cdots$};
\node at (4.15,6.62) {$\vdots$};
\cvbase{.75}{7.17}
\node[right] at (.88,7.17) {$z^*(k)$};
\cvpoint{2.65}{7.17}
\node[right,cvRed] at (2.78,7.17) {$z(k)$};
\foreach \xx/\fg/\bg/\game in {4.55/cvBlue/cvSky/A,7.12/cvAmber/cvSand/B}{
  \fill[\bg] (\xx,7.04) rectangle ++(.48,.26);
  \draw[\fg,line width=1.6pt] ({\xx+.48},7.04) -- ++(0,.26);
  \node[right] at ({\xx+.55},7.17) {Game \game};
}
\end{tikzpicture}
\caption{The shaded region associated with each interval
represents the points it can cover.
Black circles and red diamonds represent $z^*(n)$
and $z(n)$, respectively.}
\label{mmc-figure1}
\end{figure}

To remedy the mentioned issue:
let $z^*\in\omega^\omega$ to be specified
and function $M(\cdot)$ be as in \Cref{mmc-lem1playerIstrategy2}.
 Given $$\t x\geq_T (\ws_{II},M(\cdot),z^*),$$
we let $\t x$ simulate two games (simultaneously
and referred as game-A and game B)
yielding $x^A = x^B = \t x$,
$y^A, y^B$ and interval sequences
$$(I^A_n: n\in\omega), (I^B_n:n\in\omega)$$
such that 
\begin{align}\label{mmc-eq13}
&\ \ \cup_{\h n: \h n\geq n}(I^A_{\h n}\cup I^B_{\h n})\supseteq (z^*(n),\infty)\cap \omega  
\text{ for all $n\in\omega$}
\end{align}
Note that (\ref{mmc-eq13})  implies
 that (see Figure \Cref{mmc-figure1})
 \begin{align}\nonumber
 &\text{for every $z\nleq^* z^*$, one of the sequences,}\\ \nonumber
&\text{$(I^A_n: n\in\omega)$ or $(I^B_n: n\in\omega)$, \cover s $z$.
}
\end{align}

\noindent
\emph{Simulate the two games.}
Let $\t x\in 2^\omega$ 
we simulate two games 
and the simulation is computable
\footnote{That means the two yielded game history
are computable in $(\t x, \ws_{II}, M(\cdot),z^*)$.} in $(\t x, \ws_{II},M(\cdot),z^*)$
(where $z^*$ will be specified later
and $M$ is as in \Cref{mmc-lem1playerIstrategy2}).

\begin{enumerate}
\item 
At round $0$,
let player I in game-A presents $\t x(0)$ and
a tuple $\vec I_0^A$ of intervals so that
$\vec I_0^A $ include some interval $I$
with 
\begin{align}\label{mmc-eq14}
\max I\geq \max_{i\in\{0,1\}} M(\emptyset, i)\text{ and }\min I= z^*(0) 
\end{align}
such that
player II
 (by playing strategy $\ws_{II}$)
 will choose    $I^A_0= I$.
Since $z^*(0)$ is sufficiently large
 say 
 \begin{align}\label{mmc-eq15}
 z^*(0)\geq \max_{i\in \{0,1\}}M(\emptyset, i),
 \end{align}
by \Cref{mmc-lem1playerIstrategy2} (and $\min I= z^*(0) $),
such interval $I$ exists.
Let $\his^A_0$ denote the yielded game history up to round $0$
(for game-A).
There may be multiple choice for $\vec I_0^A$,
player I will presents the ``smallest" (in whatever order) one. 

\item At round $0$,
let player I in game-B presents $\t x(0)$ and
a tuple $\vec I_0^B$ of intervals so that
$\vec I_0^B $ include some interval $I$
with 
\begin{align}\label{mmc-eq142}
\max I\geq z^*(1)\text{ and }\min I= \max I^A_0 
\end{align}
such that
player II
  will choose    $I^B_0= I$.
  Since 
  $$
     \max I^A_0  \overset{(\ref{mmc-eq14})}{\geq}
   \max_{i\in\{0,1\}} M(\emptyset, i)
$$ by \Cref{mmc-lem1playerIstrategy2}, such interval $I$ exists.
Let $\his^B_0$ denote the yielded game history up to round $0$
(for game-B).
There may be multiple choice for $\vec I_0^B$,
player I will presents the ``smallest" (in whatever order) one.

\item At round $1$,
let player I in game-A
 presents $\t x(1)$ and
a tuple $\vec I_1^A$ of intervals so that
$\vec I_1^A $ include some interval $I$
with 
\begin{align}\label{mmc-eq141}
\max I\geq \max_{i\in\{0,1\}} M(\his^B_0, i)\text{ and }\min I= z^*(1) 
\end{align}
such that
player II
 (by playing strategy $\ws_{II}$)
 will choose    $I^A_1= I$.
Since $z^*(1)$ is sufficiently large
 say 
   \begin{align}\label{mmc-eq151}
  z^*(1)\geq \max_{i\in \{0,1\}}M(\his^A_0, i),
  \end{align}
by \Cref{mmc-lem1playerIstrategy2},
such interval $I$ exists.
Let $\his^A_1$ denote the yielded game history up to round $1$
(for game-A).
There may be multiple choice for $\vec I_1^A$,
player I will presents the ``smallest" (in whatever order) one. 

\item 
At round $1$,
let player I  in game-B presents $\t x(1)$ and
a tuple $\vec I_1^B$ of intervals so that
$\vec I_1^B $ include some interval $I$
with 
\begin{align}\label{mmc-eq143}
\max I\geq z^*(2)\text{ and }\min I= \max I^A_1 
\end{align}
such that
player II
  will choose    $I^B_1= I$.
  Since 
  $$
  \max I^A_1  \overset{(\ref{mmc-eq141})}{\geq}
   \max_{i\in\{0,1\}} M(\his_0^B, i)
$$ by \Cref{mmc-lem1playerIstrategy2}, such interval $I$ exists.
Let $\his^B_1$ denote the yielded game history up to round $1$
(for game-B).
There may be multiple choice for $\vec I_1^B$,
player I will presents the ``smallest" (in whatever order) one.

\item And so forth.
\end{enumerate}

\def\His{\mathrm{Hist}}

\noindent
\emph{Defining $z^*$.}
Note that for each $n\in\omega$,
there are only finitely many possible
game histories up to round $n$.
Denote by $\His^A_n, \His^B_n$ the set of these game histories
for game-A, game-B respectively.
Note that $\His^A_n$ depends on $z^*(0)\cdots z^*(n)$
and $\His^B_n$ depends on $z^*(0)\cdots z^*(n+1)$.
We let 
\begin{enumerate}
\item $z^*(0):= \max_{i\in\{0,1\}}\M(\emptyset,i)$;
\item So $\His^A_0$ is defined; and
\item Let
$z^*(1)$  be the maximum of $M(\his,i)\vee z^*(0)$
\footnote{The ``$\cdots\vee z^*(0)$" is because we would like 
$z^*$ to be increasing.} where the maximum  
 is taken
over $\his\in \His^A_0$ and $i\in \{0,1\}$;
\item So $ \His^B_0$  and $\His^A_1$ are defined; and
\item Let $z^*(2)$  be the maximum of $M(\his,i)\vee z^*(1)$ where the maximum  
 is taken
over $\his\in \His^A_1$ and $i\in \{0,1\}$;
\item And so forth.

\end{enumerate}

\emph{Verification.}
Note that our requirement for $z^*$, namely
(\ref{mmc-eq15})(\ref{mmc-eq151}) are satisfied.
Moreover, 
by (\ref{mmc-eq14})(\ref{mmc-eq142})
(also (\ref{mmc-eq141})(\ref{mmc-eq143}))
we have
\begin{align}\nonumber
\cup_{\h n:\h n\geq n}I^A_{\h n}\cup I^B_{\h n}\supseteq (z^*(n),\infty)\cap\omega.
\end{align}
Therefore,
 \begin{align}\nonumber
 &\text{for every $z\nleq^* z^*$, one of the sequences,}\\ \nonumber
&\text{$(I^A_n: n\in\omega)$ or $(I^B_n: n\in\omega)$
(say $(I^A_n:n\in\omega)$), \cover s $z$.
}
\end{align}
By winning of player II,
let $y^A$ be the binary real yielded by player II
in game-A (obviously player I yielded $\t x$), we have
$$z\nleq_T f(\t x\oplus y^A).$$
Clearly the simulation is computable
in $(\t x,z^*,M(\cdot),\ws_{II})$. i.e., $y^A\leq_T (\t x,z^*, M(\cdot),\ws_{II})$.
Combine together, we have,
for every $z\nleq^* z^*$, 
 for every $\t x\geq_T (z^*,M(\cdot),\ws_{II})$,
 $$
 z\nleq_T f(\t x\oplus y^A)\equiv_T f(\t x).
 $$
Thus $\mcal D(\geqslant_T (z^*,M(\cdot),\ws_{II}))$
is the desired Turing cone. Thus we are done.

\section*{Acknowledgement}

\noindent\textbf{Funding.} Lu Liu is supported by  National Natural Science Foundation of China grant 12471002.

\noindent\textbf{Use of AI.}  
Results in this paper are discovered and proved by   Chatgpt 6.3-Astra.
Author read, checked  and somewhat simplified the proof and take full responsibility.

\end{document}